\documentclass{ws-m3as}
\usepackage[T1]{fontenc}
\usepackage{iftex}
\ifPDFTeX
\usepackage[utf8]{inputenc}
\fi
\usepackage{lmodern}
\usepackage{mathtools,amssymb,graphicx,booktabs,array,enumitem,placeins,microtype,float}
\usepackage{xcolor,indentfirst}
\usepackage{multirow,needspace}
\makeatletter
\def\hyper@nopatch@thm{}
\makeatother
\usepackage[hidelinks,hypertexnames=false]{hyperref}
\makeatletter
\let\journal@begintheorem\@begintheorem
\def\@begintheorem#1#2#3{\journal@begintheorem{#1}{#2}{#3}\phantomsection\ignorespaces}
\let\journal@opargbegintheorem\@opargbegintheorem
\def\@opargbegintheorem#1#2#3{\journal@opargbegintheorem{#1}{#2}{#3}\phantomsection\ignorespaces}
\makeatother

\let\trimmarks\relax
\ifdefined\pdfpagewidth\pdfpagewidth=\paperwidth\fi
\ifdefined\pdfpageheight\pdfpageheight=\paperheight\fi
\ifdefined\pdfminorversion\pdfminorversion=7\fi
\def\sloppy{\tolerance=9999\emergencystretch=1.5em\hfuzz=.1pt\vfuzz=.1pt}
\allowdisplaybreaks[2]
\newcommand{\R}{\mathbb R}
\newcommand{\chihat}{\widehat{\chi}}
\newcommand{\dd}{\mathrm d}

\DeclareMathOperator{\supp}{supp}
\DeclareMathOperator{\Lip}{Lip}
\renewcommand{\cite}[2][]{[\refcite{#2}\if\relax\detokenize{#1}\relax\else, #1\fi]}

\let\ordinarylim\lim
\let\ordinarylimsup\limsup
\let\ordinaryliminf\liminf
\renewcommand{\lim}{\ordinarylim\limits}
\renewcommand{\limsup}{\ordinarylimsup\limits}
\renewcommand{\liminf}{\ordinaryliminf\limits}
\newcommand{\tablecaptionspacing}{%
\setlength{\abovecaptionskip}{0pt}%
\setlength{\belowcaptionskip}{8pt}%
}
\newcommand{\proofbox}{\hbox{\fboxsep0pt\fbox{\phantom{\vrule width5pt height5pt depth0pt}}}}
\newcommand{\proofendmark}{\ifhmode\else\nobreak\fi\leavevmode\unskip\penalty9999\hbox{}\nobreak\hfill\quad\proofbox}
\renewenvironment{proof}[1][Proof]{\par\addvspace{12pt plus3pt minus3pt}\global\logotrue \noindent{\bfseries #1.\hskip.5em}\ignorespaces }{\iflogo\proofendmark\global\logofalse\fi\par\addvspace{12pt plus3pt minus3pt}}
\hypersetup{pdftitle={Finite-time blow-up and sharp traveling waves in an attractive hyperbolic Keller-Segel equation}, pdfauthor={Xinyue Cao and Quentin Griette}}
\title{Finite-time blow-up and sharp traveling waves\\ in an attractive hyperbolic Keller--Segel equation}
\author{Xinyue Cao\thanks{Corresponding author.}}
\address{School of Mathematical Sciences, Beijing Normal University, and\\ Laboratory of Mathematics and Complex Systems, Ministry of Education,\\ Beijing 100875, China\\ \email{xinyue.cao@mail.bnu.edu.cn}}
\author{Quentin Griette}
\address{Universit\'e Le Havre Normandie, Normandie Univ., LMAH UR 3821,\\ 76600 Le Havre, France\\ \email{quentin.griette@univ-lehavre.fr}}

\renewcommand{\footnoterule}{\kern-3.4pt\hrule width .3\columnwidth height .4pt depth 0pt\kern2.6pt}
\begin{document}
\maketitle

\begin{abstract}
In this paper, we study an attractive hyperbolic Keller--Segel equation with logistic growth and classify solution behavior according to the relative strength of chemotactic sensitivity and signal diffusivity. We first establish the existence and uniqueness of integrated solutions for bounded nonnegative initial data and prove global existence when sensitivity does not exceed diffusivity, with uniform boundedness under strict inequality. For nonzero, nonnegative, continuously differentiable initial data with compact support, we further use contraction of the support to prove exponential growth of the maximum density at rate one when sensitivity equals diffusivity and finite-time blow-up when sensitivity exceeds diffusivity, together with explicit upper bounds on the maximal existence time. These results identify a sharp transition from bounded evolution through exponential growth to finite-time blow-up. In addition, when sensitivity is smaller than diffusivity, we use a shooting argument to construct discontinuous sharp traveling waves and obtain explicit bounds on their speeds and interface densities. In contrast to the repulsive case studied by Fu, Griette, and Magal~\cite{ref11}, where sharp traveling waves have decreasing density profiles and propagate towards the empty region, the waves constructed here have strictly increasing density profiles above the carrying capacity on the occupied side, while their interfaces move towards the occupied region. Finally, numerical simulations illustrate these waves and the evolution of an initial front.
\end{abstract}

\section{Introduction}\label{sec:introduction}

We consider the following attractive hyperbolic Keller--Segel equation with logistic growth:
\begin{equation}\label{eq:density}
\partial_t u(t,x)+\chi\partial_x\bigl(u(t,x)\partial_x p(t,x)\bigr)=u(t,x)(1-u(t,x)),\qquad t>0,\quad x\in\R,
\end{equation}
where $u$ denotes the population density, $\chi>0$ is the chemotactic sensitivity, and $p$ is the concentration of a chemical signal produced by the population. The signal satisfies
\begin{equation}\label{eq:pressure}
-\sigma^2p_{xx}(t,x)+p(t,x)=u(t,x),\qquad t>0,\quad x\in\R,
\end{equation}
where $\sigma>0$ is the characteristic interaction length and $\sigma^2$ is the signal diffusion coefficient in the normalized equation.

From a biological perspective, the model describes how a chemical signal guides cell movement and how population growth is limited at high densities. Equation~\eqref{eq:pressure} expresses a balance between signal diffusion, production by the population, and degradation. This elliptic relation assumes that the signal adjusts much faster than the population evolves, so its spatial distribution is determined by the current population density at each time. In~\eqref{eq:density}, the flux $\chi up_x$ describes directed cell movement with velocity $\chi p_x$ towards higher signal concentrations, while random cell motion is neglected. This response can promote aggregation, in contrast to the repulsive model studied by Fu, Griette, and Magal~\cite{ref11}, in which cells move with velocity $-\chi p_x$ towards lower values of the corresponding field, which is interpreted as pressure in that model. The logistic term $u(1-u)$ describes growth limited by crowding or competition for resources, with both the growth rate and carrying capacity normalized to one; it gives positive net growth for $0<u<1$ and negative net growth for $u>1$. Nevertheless, chemotactic influx can raise the local density above the carrying capacity even when the logistic term is negative. This competition between aggregation and growth limitation motivates the investigation of whether the population density remains bounded or grows without bound.

The mathematical study of chemotaxis dates back to Patlak~\cite{ref20}, who derived a Fokker--Planck type equation from random walks with directional persistence and external bias in 1953. Keller and Segel~\cite{ref17} subsequently developed a mathematical model for the aggregation of slime mold cells in 1970 and explained the onset of aggregation through the instability of a spatially homogeneous state. In 1971, they further derived an expression for the chemotactic flux from the responses of individual cells to chemical gradients~\cite{ref18}. These studies laid the foundation for the Keller--Segel model, also known as the Patlak--Keller--Segel model. A commonly studied simplified form is
\begin{equation*}
\left\{
\begin{aligned}
\partial_t u&=\Delta u-\chi\nabla\cdot(u\nabla p),\\
\tau\partial_t p&=\sigma^2\Delta p-p+u,
\end{aligned}
\right.
\qquad t>0,\quad x\in\R^N,
\end{equation*}
where $N\geq1$ is the spatial dimension and $\tau\geq0$ is a relaxation time parameter for the chemical signal. When $\tau>0$, both equations are parabolic, giving the parabolic--parabolic Keller--Segel model; when $\tau=0$, the signal equation is elliptic, giving the parabolic--elliptic model.

In these models, population diffusion smooths spatial variations in the density and competes with chemotactic aggregation, leading to questions of global existence, boundedness, and finite-time blow-up. For related parabolic--elliptic variants, J\"ager and Luckhaus~\cite{ref16} proved blow-up in finite time for a class of radially symmetric solutions in two dimensions; Blanchet, Dolbeault, and Perthame~\cite{ref2} studied the critical mass governing global existence and blow-up for the planar model with Newtonian interaction, where $-\Delta p=u$. More generally, for aggregation and diffusion equations, Carrillo, Craig, and Yao~\cite{CarrilloCraigYao2019} reviewed the dynamics, long-time behavior, and singular limits. Carrillo, Hittmeir, Volzone, and Yao~\cite{CarrilloHittmeirVolzoneYao2019} established radial symmetry of equilibria under suitable assumptions and, for the planar Newtonian model with porous medium diffusion, convergence to the equilibrium with the same mass and center of mass. Further background on chemotaxis and its mathematical modeling is given by Horstmann~\cite{ref15} and Hillen and Painter~\cite{ref14}.

In addition to diffusion, population growth and its regulation affect the balance with aggregation. These effects can be incorporated by adding a logistic reaction term to the density equation:
\begin{equation*}
\left\{
\begin{aligned}
\partial_t u&=\Delta u-\chi\nabla\cdot(u\nabla p)+u(1-u),\\
\tau\partial_t p&=\sigma^2\Delta p-p+u,
\end{aligned}
\right.
\qquad t>0,\quad x\in\R^N.
\end{equation*}
Mimura and Tsujikawa~\cite{MimuraTsujikawa1996} studied a related model combining population diffusion, chemotaxis, and growth. Under the assumption that diffusion and chemotaxis are slow relative to growth, they derived an evolution equation for the aggregating region and obtained conditions for the existence and stability of radially symmetric equilibria of the resulting equation. Tello and Winkler~\cite{TW2007} subsequently proved global boundedness of classical solutions for a chemotaxis model with a logistic source on bounded domains when the spatial dimension does not exceed two or the logistic damping is sufficiently strong. Related mechanisms also arise in the tumor invasion model of Tao and Winkler~\cite{TaoWinkler2011}, which combines chemotaxis, haptotaxis, nonlinear diffusion, and logistic damping. Their $L^p$ estimates yield global existence and uniqueness of classical solutions under explicit conditions relating the nonlinear diffusion exponent to the spatial dimension.

Returning to \eqref{eq:density}--\eqref{eq:pressure}, population diffusion is absent, so logistic damping must control aggregation without the regularizing effect of diffusion. Moreover, the elliptic equation for $p$ makes the transport velocity depend nonlocally on $u$. For related models without population diffusion, Perthame and Dalibard~\cite{ref22} established entropy solutions for a hyperbolic Keller--Segel model with a limited chemotactic flux. In the attractive case on bounded intervals with homogeneous Neumann boundary conditions, Winkler~\cite{W2014} proved local solvability, global existence under sufficiently strong logistic damping, and finite-time blow-up under an initial $L^p$ largeness condition when the damping is weaker. He also connected this blow-up with densities exceeding any prescribed level for sufficiently small positive population diffusion. Lankeit~\cite{L2015} obtained global existence and blow-up results in a radially symmetric setting on balls with homogeneous Neumann boundary conditions. Kang and Stevens~\cite{KS2016} studied global existence and blow-up for related chemotaxis models with logistic growth on bounded domains and in the whole space, including the case without population diffusion.

These results lead us to ask whether aggregation forces blow-up for every nonzero population with compact support when damping is weak, and how the density behaves at the critical balance. Our first contribution addresses these questions for the Cauchy problem \eqref{eq:density}--\eqref{eq:pressure} on $\R$. To express the parameter dependence, we introduce the ratio of chemotactic sensitivity to signal diffusivity:
\begin{equation}\label{eq:chi-ratio}
\chihat:=\frac{\chi}{\sigma^2}.
\end{equation}
Using characteristics, we establish existence and uniqueness of integrated solutions for bounded nonnegative initial data together with a continuation criterion, and prove global existence for $0<\chihat\leq1$ and uniform boundedness for $0<\chihat<1$. Combining these results with the growth and blow-up estimates gives a complete parameter classification of these three behaviors for every nonnegative, nonzero initial datum $u_0\in C_c^1(\R)$, with exponential growth referring to the maximum density $\|u(t,\cdot)\|_{L^\infty}$:
\begin{equation*}
\begin{array}{r@{\;}c@{\quad}l}
0<\chihat<1 & : & \text{global existence and uniform boundedness},\\[2pt]
\chihat=1 & : & \text{global existence with exponential growth at rate one},\\[2pt]
\chihat>1 & : & \text{finite-time blow-up}.
\end{array}
\end{equation*}
Our results establish this classification for the full parameter range $\chihat>0$. In particular, the blow-up conclusion requires neither a large initial mass nor a large maximum density, and the critical case is resolved by upper and lower bounds with the same exponential rate. For $\chihat>1$, the positive quadratic term $(\chihat-1)u^2$ does not by itself imply blow-up, since the nonlocal contribution $-\chihat up$ has the opposite sign along characteristics. To overcome this difficulty, support contraction is used to obtain a uniform bound on the time integral of the signal concentration throughout the maximal existence interval. This estimate connects the geometry of the occupied region with density growth and controls the accumulated nonlocal contribution even when the maximum density becomes unbounded. It therefore provides a common argument for the critical exponential growth and supercritical blow-up, together with an explicit upper bound on the blow-up time. Biologically, these results describe three different outcomes of aggregation under logistic growth regulation. When $0<\chihat<1$, growth limitation prevents unbounded cell accumulation despite the absence of population diffusion, although the density may exceed the carrying capacity. For the compactly supported initial data considered above, the case $\chihat=1$ corresponds to a balance between the local quadratic contribution of aggregation and logistic damping, yet the maximum density still grows exponentially as the occupied region contracts. For the same class of initial data, $\chihat>1$ leads to finite-time blow-up, showing that aggregation can overcome growth regulation even when the initial mass and maximum density are small. Such blow-up represents extreme local concentration within this simplified model, rather than a physically infinite cell density.

We next investigate the existence and properties of discontinuous sharp traveling waves. Beyond the classification of density growth, the motion of the boundary between occupied and empty regions raises a related question about spatial propagation. We therefore seek solutions that retain their shape while moving at a constant speed and connect the occupied equilibrium to the empty state. Such waves describe propagation patterns within the regime of global boundedness and reveal how attraction affects the direction of boundary motion and the density near the interface.

For models with population diffusion, Nadin, Perthame, and Ryzhik~\cite{ref19} established traveling wave existence for a Keller--Segel model with Fisher growth under restrictions on the chemotactic sensitivity. Salako and Shen~\cite{ref23} studied spreading speeds and traveling waves for a parabolic--elliptic chemotaxis model with logistic growth, and subsequently proved wave existence for a related parabolic--parabolic model~\cite{ref24}. In the absence of population diffusion, Fu, Griette, and Magal~\cite{ref9,ref10,ref11} studied the repulsive case and developed a characteristic formulation for bounded densities. In~\cite{ref11}, they used the Schauder fixed point theorem to construct discontinuous sharp waves for a restricted range of $\chihat$; these waves have decreasing density profiles bounded by the carrying capacity and propagate towards the empty region. Griette, Henderson, and Turanova~\cite{ref12} studied speed enhancement by repulsive chemotaxis and, through a limit of waves with population diffusion, constructed discontinuous waves for all positive parameter values in the repulsive hyperbolic model. Griette, Magal, and Zhao~\cite{ref13} also constructed traveling waves with continuous profiles for that model.

For the attractive waves constructed here, the density increases towards the interface, in contrast to the decreasing profiles in the repulsive construction. A central difficulty is that the transport velocity in the moving frame vanishes at the interface, where the signal profile and its first derivative must match their continuation into the empty region. Continuous dependence for regular ordinary differential equations therefore does not by itself control the terminal values at this singular interface. Starting from an unstable branch of the occupied equilibrium, the construction combines bounds along the orbit with estimates that remain uniform as regular transverse sections approach the singular endpoint. These estimates yield a continuous scalar matching function, and a change of sign selects the wave parameter. Our results therefore establish the existence of discontinuous sharp traveling waves throughout the parameter range $0<\chihat<1$, together with explicit bounds on their speeds and interface densities. The resulting interfaces move to the left, while the density profiles are strictly increasing and remain above the carrying capacity on the occupied side. Thus global boundedness is compatible with local crowding and retreat of the occupied region.

To sum up, the Cauchy theory and the wave construction connect control of the population density with the geometry of its occupied region in a model without population diffusion. The two key estimates address distinct difficulties: contraction of the support controls the nonlocal contribution over time, and uniform endpoint estimates reduce a singular interface problem to continuous scalar matching. Numerical simulations complement the analysis by illustrating the sharp profiles and the evolution of an initial front.

This paper is organized as follows. In Sec.~\ref{sec:main}, the notion of an integrated solution is introduced and the main results are stated. In Sec.~\ref{sec:numerics}, numerical simulations illustrate the sharp waves and the evolution from an initial front. In Sec.~\ref{sec:cauchy}, the Cauchy results are proved through a characteristic construction, continuation, and estimates based on mass and support contraction. In Sec.~\ref{sec:waves}, a shooting argument establishes the existence of sharp traveling waves by matching at the singular endpoint. Finally, \ref{sec:appendix} describes the numerical schemes and their parameters.

\section{Preliminaries and Main Results}\label{sec:main}

In this section, we introduce the notation and solution concepts, followed by the main results for the Cauchy problem and discontinuous sharp traveling waves.

\noindent\textbf{Notation.}
\begin{itemize}[leftmargin=*,itemsep=3pt,topsep=4pt]

\item $L^p(\R)$ and $W^{k,p}(\R)$ denote the usual Lebesgue and Sobolev spaces, respectively, where $1\leq p\leq\infty$ and $k\geq1$ is an integer. The space $C_c(\R)$ consists of continuous functions with compact support, and
\begin{equation*}
C_c^1(\R):=C^1(\R)\cap C_c(\R),\qquad C_b^1(\R):=\{f\in C^1(\R):f,f'\in L^\infty(\R)\}.
\end{equation*}

\item $BV(\R)$ and $BV_{\mathrm{loc}}(\R)$ denote the spaces of integrable functions of bounded variation and functions of locally bounded variation, respectively. The space $\mathcal D(\R):=C_c^\infty(\R)$ consists of test functions, and $\mathcal D'(\R)$ is its topological dual, the space of distributions.

\item The space of nonnegative bounded functions is denoted by
\begin{equation*}
L^\infty_+(\R):=\{f\in L^\infty(\R):f\geq0\text{ a.e. in }\R\}.
\end{equation*}
For $T>0$, $L^\infty([0,T];L^\infty(\R))$ denotes the space of measurable functions $u$ on $[0,T]\times\R$ satisfying
\begin{equation*}
\operatorname*{ess\,sup}_{(t,x)\in[0,T]\times\R}|u(t,x)|<\infty.
\end{equation*}

\item For $\eta>0$, the weighted space $L^1_\eta(\R)$ is defined by
\begin{equation*}
L^1_\eta(\R):=\left\{f\in L^1_{\mathrm{loc}}(\R):\int_\R|f(x)|e^{-\eta|x|}\,\dd x<\infty\right\},
\end{equation*}
with norm
\begin{equation*}
\|f\|_{L^1_\eta}:=\frac{\eta}{2}\int_\R|f(x)|e^{-\eta|x|}\,\dd x,
\end{equation*}
under which $L^1_\eta(\R)$ is a Banach space and $\|f\|_{L^1_\eta}\leq\|f\|_{L^\infty}$ for every $f\in L^\infty(\R)$.

\end{itemize}

The Cauchy problem consists of \eqref{eq:density}--\eqref{eq:pressure} with a bounded nonnegative initial datum $u_0\in L^\infty_+(\R)$ and the initial condition
\begin{equation}\label{eq:initial-data}
u(0,x)=u_0(x),\qquad\text{for a.e. }x\in\R.
\end{equation}
For a bounded density $u(t,\cdot)$, the unique bounded solution of \eqref{eq:pressure} is
\begin{equation*}
p(t,\cdot)=\rho*u(t,\cdot),\qquad \rho(x)=\frac{1}{2\sigma}e^{-\frac{|x|}{\sigma}},
\end{equation*}
where $\rho$ is the Bessel kernel, and \eqref{eq:pressure} gives the identity
\begin{equation}\label{eq:pressure-identity}
p_{xx}(t,x)=\frac{p(t,x)-u(t,x)}{\sigma^2},\qquad\text{for a.e. }x\in\R.
\end{equation}

We next define integrated solutions of the Cauchy problem~\eqref{eq:density}--\eqref{eq:pressure}.

\begin{definition}[Integrated solution]\label{def:integrated-solution}
	Let $\eta>0$, $u_0\in L^\infty_+(\R)$, and $T>0$. A nonnegative measurable function
	\begin{equation*}
		u\in C\bigl([0,T];L^1_\eta(\R)\bigr)\cap L^\infty\bigl([0,T];L^\infty(\R)\bigr),
	\end{equation*}
	with associated signal $p=\rho*u$, is called an integrated solution of the Cauchy problem \eqref{eq:density}--\eqref{eq:pressure} with initial condition \eqref{eq:initial-data} if the characteristic equation
	\begin{equation}\label{eq:characteristics}
		\frac{\mathrm{d}}{\mathrm{d}t}h(t,x)=\chi p_x(t,h(t,x)),\qquad h(0,x)=x
	\end{equation}
	has a solution $h(\cdot,x)\in C^1([0,T])$ for each $x\in\R$, such that, for each $t\in[0,T]$, the map $h(t,\cdot)$ is an increasing bijection of $\R$ and both $h(t,\cdot)$ and its inverse are Lipschitz continuous, and, for almost every $x\in\R$, the map $t\mapsto u(t,h(t,x))$ has an absolutely continuous representative on $[0,T]$ satisfying
	\begin{equation}\label{eq:characteristic-density}
		\begin{cases}
			\displaystyle
			\frac{\mathrm{d}}{\mathrm{d}t}u(t,h(t,x))
			=u(t,h(t,x))\left[1-\chihat p(t,h(t,x))-(1-\chihat)u(t,h(t,x))\right],\\[4pt]
			u(0,x)=u_0(x),
		\end{cases}
	\end{equation}
	where the differential identity holds for a.e. $t\in(0,T)$ and $\chihat$ is defined in \eqref{eq:chi-ratio}.
\end{definition}

The following theorem establishes existence and uniqueness for bounded nonnegative initial data, including discontinuous data, and gives a continuation criterion.

\begin{theorem}\label{thm:local-existence}
	For every $u_0\in L^\infty_+(\R)$, there exists a maximal existence time $T_{\max}\in(0,\infty]$ such that, for every $0<T<T_{\max}$, the Cauchy problem \eqref{eq:density}--\eqref{eq:pressure} with \eqref{eq:initial-data} admits a unique integrated solution on $[0,T]$. If $T_{\max}<\infty$, then
	\begin{equation}\label{eq:continuation-criterion}
		\int_0^{T_{\max}}\|u(t,\cdot)\|_{L^\infty}\,\dd t=+\infty,
		\qquad
		\lim_{t\to T_{\max}^{-}}\|u(t,\cdot)\|_{L^\infty}=+\infty.
	\end{equation}
\end{theorem}

In view of the continuation criterion, global existence follows once suitable bounds on the density are established. Such bounds are available for $0<\chihat\leq1$.

\begin{theorem}\label{thm:global}
For $u_0\in L^\infty_+(\R)$ and $0<\chihat\leq1$, the solution in Theorem~\ref{thm:local-existence} is global and satisfies
\begin{equation}\label{eq:uniform-bound}
\|u(t,\cdot)\|_{L^\infty}\leq\max\left\{\|u_0\|_{L^\infty},\frac{1}{1-\chihat}\right\},\qquad t\geq0,\quad 0<\chihat<1,
\end{equation}
and
\begin{equation}\label{eq:critical-upper-bound}
\|u(t,\cdot)\|_{L^\infty}\leq e^t\|u_0\|_{L^\infty},\qquad t\geq0,\quad\chihat=1.
\end{equation}
\end{theorem}

For nonzero, nonnegative initial data in $C_c^1(\R)$, support contraction gives a positive exponential lower bound for the maximum density when $\chihat=1$ and forces blow-up when $\chihat>1$, as stated in the following theorem.

\begin{theorem}\label{thm:compact-data}
For $u_0\in C_c^1(\R)$ satisfying $u_0\geq0$ and $u_0\not\equiv0$, let $[a_0,b_0]$ be the smallest closed interval containing $\supp u_0$, set
\begin{equation*}
L_0:=b_0-a_0,\qquad K_0:=e^{\frac{L_0}{2\sigma}}-1,
\end{equation*}
and denote by $T_{\max}$ the maximal existence time in Theorem~\ref{thm:local-existence}.
\begin{enumerate}[label=\textup{(\roman*)},leftmargin=*]
\item If $\chihat>1$, then $T_{\max}<\infty$ and
\begin{equation}\label{eq:compact-time-bound}
T_{\max}\leq\log\left(1+\frac{e^{K_0}}{(\chihat-1)\|u_0\|_{L^\infty}}\right).
\end{equation}
\item If $\chihat=1$, then $T_{\max}=\infty$ and
\begin{equation}\label{eq:critical-growth}
e^{-K_0}\|u_0\|_{L^\infty}e^t\leq\|u(t,\cdot)\|_{L^\infty}\leq\|u_0\|_{L^\infty}e^t,\qquad t\geq0,
\end{equation}
so that
\begin{equation*}
\lim_{t\to\infty}\frac{\log\|u(t,\cdot)\|_{L^\infty}}{t}=1.
\end{equation*}
\end{enumerate}
\end{theorem}

When $\chihat>1$, the following proposition gives another upper bound on the maximal existence time in terms of the initial density at a selected point, under an explicit condition on the initial total mass.

\begin{proposition}\label{prop:mass-time-bound}
For $\chihat>1$ and $u_0\in C_c^1(\R)$ satisfying $u_0\geq0$, choose $x_0\in\R$ and $a\in(0,1)$ with $u_0(x_0)>0$ and define
\begin{equation*}
T_a(u_0,x_0):=\frac{1}{a}\log\left(1+\frac{a}{(\chihat-1)u_0(x_0)}\right).
\end{equation*}
If
\begin{equation}\label{eq:small-mass-condition}
\|u_0\|_{L^1}\leq\frac{2\sigma(1-a)}{\chihat}\exp\bigl(-T_a(u_0,x_0)\bigr),
\end{equation}
then $T_{\max}\leq T_a(u_0,x_0)$, where $T_{\max}$ is the maximal existence time in Theorem~\ref{thm:local-existence}.
\end{proposition}

\begin{remark}
	Theorem~\ref{thm:compact-data}(i) establishes finite-time blow-up
	for every nonzero, nonnegative initial datum in $C_c^1(\mathbb{R})$
	when $\chihat>1$.
	Under the additional condition~\eqref{eq:small-mass-condition},
	Proposition~\ref{prop:mass-time-bound} supplements this conclusion
	with an alternative upper bound on the maximal existence time
	that does not explicitly involve the diameter of the initial support.
	The smallness condition is therefore sufficient for this quantitative
	estimate, but is not necessary for finite-time blow-up.
	Moreover, for fixed $a\in(0,1)$, choosing $x_0$ at a maximum of $u_0$
	minimizes $T_a(u_0,x_0)$ among all admissible choices of $x_0$
	and makes condition~\eqref{eq:small-mass-condition} least restrictive.
\end{remark}

To describe propagation with a fixed profile, we next consider traveling waves connecting the occupied equilibrium to the empty state, with a finite right interface for sharp profiles.
\begin{definition}[Traveling wave]\label{def:traveling-wave}
A traveling wave is a global integrated solution of \eqref{eq:density}--\eqref{eq:pressure} for which there exist $c\in\R$ and a profile $U\in L^\infty_+(\R)$ such that
\begin{equation*}
u(t,x)=U(x-ct),\qquad p(t,x)=P(x-ct),\qquad P=\rho*U,
\end{equation*}
for almost every $(t,x)\in[0,\infty)\times\R$, where $c$ is the wave speed and $U$ has a representative satisfying
\begin{equation*}
\lim_{z\to-\infty}U(z)=1,\qquad \lim_{z\to+\infty}U(z)=0,
\end{equation*}
and the corresponding initial value is $u_0=U$. The wave is said to have a sharp right interface if, up to a spatial translation, its profile satisfies $U>0$ almost everywhere on $(-\infty,0)$ and $U=0$ almost everywhere on $[0,\infty)$. Such a wave is discontinuous at the interface if the left limit $U(0^-)$ exists and is positive.
\end{definition}

In the moving coordinate $z=x-ct$, the profiles satisfy, wherever they are sufficiently smooth,
\begin{equation*}
-cU'+\chi(UP')'=U(1-U),\qquad -\sigma^2P''+P=U,
\end{equation*}
where primes denote differentiation with respect to $z$. Introducing the transport coefficient in the moving frame,
\begin{equation*}
	Q(z):=-c+\chi P'(z),
\end{equation*}
we obtain
\begin{equation*}
	QU'=U\bigl[1-\chihat P-(1-\chihat)U\bigr],\qquad Q'=\chihat(P-U).
\end{equation*}
These identities yield the conservative equation
\begin{equation}\label{eq:sharp-conservative}
(QU)'=U(1-U),
\end{equation}
which remains meaningful in the sense of distributions when $U$ has a jump.

For a discontinuous sharp profile with right interface at $0$, the bounded signal on the empty side satisfies
\begin{equation}\label{eq:empty-pressure}
P(z)=P(0)e^{-\frac{z}{\sigma}},\qquad z\geq0.
\end{equation}
The locally integrable right-hand side of \eqref{eq:sharp-conservative} excludes a jump in $QU$. Since $U(0^-)>0$, $U(0^+)=0$, and $Q$ is continuous, this gives $Q(0)=0$. The positivity and continuous differentiability of $P=\rho*U$ then yield
\begin{equation*}
c=\chi P'(0)=-\frac{\chi}{\sigma}P(0)<0.
\end{equation*}
Thus the interface moves to the left. The next theorem gives existence and bounds on the speed and interface density.

\Needspace{0.55\textheight}
\begin{theorem}\label{thm:sharp-wave}
For every $0<\chihat<1$, there exist a parameter $\mu_*$ satisfying
\begin{equation}\label{eq:matching-parameter}
\frac{1}{2}<\mu_*<\frac{1}{1+\sqrt{1-\chihat}}
\end{equation}
and a traveling wave $u(t,x)=U(x-ct)$ of \eqref{eq:density}--\eqref{eq:pressure} that has a sharp right interface and is discontinuous there, with signal profile $P=\rho*U$ and
\begin{equation}\label{eq:wave-interface}
c=-\chihat\sigma\mu_*<0,\qquad U(0^-)=\frac{1-\chihat\mu_*}{1-\chihat}.
\end{equation}
The density profile $U$ belongs to $BV_{\mathrm{loc}}(\R)$, is continuously differentiable on $(-\infty,0)$, and satisfies
\begin{equation*}
U(z)>1,\qquad U'(z)>0,\qquad Q(z)>0,\qquad z<0.
\end{equation*}
Moreover, the speed and interface density satisfy
\begin{equation}\label{eq:wave-speed-bounds}
-\sigma\left(1-\sqrt{1-\chihat}\right)<c<-\frac{\chihat\sigma}{2}<0,
\end{equation}
and
\begin{equation}\label{eq:interface-density-bounds}
\frac{1}{\sqrt{1-\chihat}}<U(0^-)<\frac{2-\chihat}{2(1-\chihat)}.
\end{equation}
The wave also satisfies $Q(0)=0$, with \eqref{eq:sharp-conservative} holding in $\mathcal D'(\R)$.
\end{theorem}

Finally, we summarize our main results in Table~\ref{table:results}, which lists the assumptions on the initial data and the parameter ranges together with the corresponding conclusions. 
\begin{table}[!htbp]
\centering
\tablecaptionspacing
\caption{Initial data, parameter ranges, and main results.}\label{table:results}
\footnotesize
\renewcommand{\arraystretch}{1.12}
\setlength{\tabcolsep}{5pt}
\setlength{\extrarowheight}{1pt}
\setlength{\arrayrulewidth}{0.4pt}
\begin{tabular}{@{}>{\centering\arraybackslash}m{0.29\linewidth}|>{\centering\arraybackslash}m{0.20\linewidth}|>{\centering\arraybackslash}m{\dimexpr0.51\linewidth-4\tabcolsep-2\arrayrulewidth\relax}@{}}
\hline
\mbox{\textbf{Initial data}} & \mbox{\textbf{Parameter range}} & \textbf{Conclusion} \\
\hline
$u_0\in L^\infty_+(\R)$
& \multicolumn{2}{@{}c@{}}{\begin{tabular}{>{\centering\arraybackslash}m{0.20\linewidth}|>{\centering\arraybackslash}m{\dimexpr0.51\linewidth-4\tabcolsep-2\arrayrulewidth\relax}@{}}
$\chihat>0$ & Local existence, uniqueness, and continuation (\textbf{Theorem~\ref{thm:local-existence}}). \\
\hline
$0<\chihat<1$ & Global existence and uniform boundedness (\textbf{Theorem~\ref{thm:global}}). \\
\hline
$\chihat=1$ & Global existence with an exponential upper bound (\textbf{Theorem~\ref{thm:global}}). \\
\end{tabular}} \\
\hline
$u_0\in C_c^1(\R)$, $u_0\geq0$, $u_0\not\equiv0$
& \multicolumn{2}{@{}c@{}}{\begin{tabular}{>{\centering\arraybackslash}m{0.20\linewidth}|>{\centering\arraybackslash}m{\dimexpr0.51\linewidth-4\tabcolsep-2\arrayrulewidth\relax}@{}}
$0<\chihat<1$ & Global existence and uniform boundedness (\textbf{Theorem~\ref{thm:global}}). \\
\hline
$\chihat=1$ & Global existence; maximum density grows at exponential rate $1$ (\textbf{Theorem~\ref{thm:compact-data}\textup{(ii)}}). \\
\hline
$\chihat>1$ & Finite-time blow-up; upper bound on $T_{\max}$ (\textbf{Theorem~\ref{thm:compact-data}\textup{(i)}}). \\
\end{tabular}} \\
\hline
$u_0\in C_c^1(\R)$, $u_0\geq0$, $u_0(x_0)>0$ for some $x_0\in\R$, and \eqref{eq:small-mass-condition} for some $a\in(0,1)$
& $\chihat>1$
& $T_{\max}\leq T_a(u_0,x_0)$ (\textbf{Proposition~\ref{prop:mass-time-bound}}). \\
\hline
A constructed wave profile $u_0=U\in L^\infty_+(\R)$
& $0<\chihat<1$
& Discontinuous sharp wave; $c<0$ and $U>1$ on $(-\infty,0)$ (\textbf{Theorem~\ref{thm:sharp-wave}}). \\
\hline
\end{tabular}
\end{table}

\FloatBarrier

\section{Numerical Simulations}\label{sec:numerics}

The computations use $\sigma=1$ and illustrate the sharp waves and the evolution from an initial front. The Cauchy problem is approximated on $(-L,L)$ with homogeneous Neumann conditions $p_x(t,\pm L)=0$, which give zero transport flux at the endpoints. We use forward Euler time stepping and upwind spatial discretization, adapted from Fu, Griette, and Magal~\cite[Appendix~B]{ref11} by replacing the repulsive velocity with $\chi p_x$; the scheme and parameters are given in \mbox{\ref{sec:appendix}}.

\subsection{Numerical shooting for sharp traveling waves}

\begin{figure}[!htbp]
\centering
\includegraphics[width=0.70\linewidth]{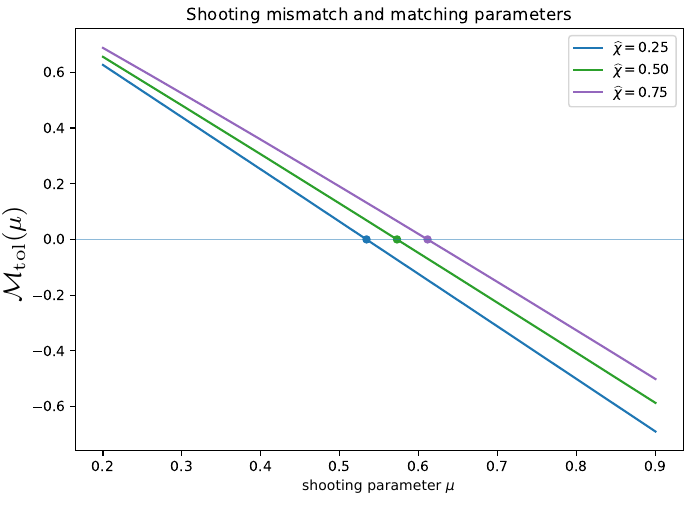}
\caption{(Color online) Numerical matching function $\mathcal M_{\mathrm{tol}}$ for $\chihat=0.25,0.50,0.75$. The marked zeros give the computed matching parameters.}\label{fig:matching}
\end{figure}

For $0<\chihat<1$ and a shooting parameter $\mu\in(0,1)$, introduce the rescaling
\begin{equation}\label{eq:wave-rescaling}
\zeta:=\frac{z}{\sigma},\qquad \mu:=-\frac{c}{\chihat\sigma},\qquad R(\zeta):=\frac{Q(\sigma\zeta)}{\chihat\sigma}.
\end{equation}
Setting $\widetilde U(\zeta)=U(\sigma\zeta)$ and $\widetilde P(\zeta)=P(\sigma\zeta)$ and omitting the tildes, we write the profile equations as
\begin{equation}\label{eq:profile-ode}
\chihat R U_\zeta=U\bigl[1-\chihat P-(1-\chihat)U\bigr],\qquad P_\zeta=R-\mu,\qquad R_\zeta=P-U.
\end{equation}
Integration starts near the equilibrium $(1,1,\mu)$ in the unstable direction for which $U$ increases and stops at $R=R_{\mathrm{tol}}=10^{-7}$. The signal concentration at this section defines the numerical matching function shown in Fig.~\ref{fig:matching}:
\begin{equation}\label{eq:numerical-matching}
\mathcal M_{\mathrm{tol}}(\mu):=\left.P\right|_{R=R_{\mathrm{tol}}}-\mu.
\end{equation}

The computed zeros are numerical approximations to parameters satisfying the exact matching condition in Theorem~\ref{thm:sharp-wave}. At a zero of $\mathcal M_{\mathrm{tol}}$, the signal derivatives with respect to $\zeta$ still differ by $R_{\mathrm{tol}}$, so the interface matching condition is not satisfied exactly.

The corresponding approximations of the matching parameter, speed, and interface density are listed in Table~\ref{tab:wave-parameters}, with the latter two evaluated from \eqref{eq:wave-interface}.

\begin{table}[!htbp]
\centering
\tablecaptionspacing
\caption{Numerical matching parameters, wave speeds, and interface densities for $\sigma=1$.}\label{tab:wave-parameters}
\footnotesize
\renewcommand{\arraystretch}{1.12}
\setlength{\tabcolsep}{5pt}
\setlength{\extrarowheight}{1pt}
\setlength{\arrayrulewidth}{0.4pt}
\begin{tabular}{c|c|c|c}
\hline
$\chihat$ & $\mu_*$ & $c$ & $U(0^-)$\\
\hline
0.25 & 0.533923 & $-0.133481$ & 1.155359\\
\hline
0.50 & 0.572553 & $-0.286276$ & 1.427447\\
\hline
0.75 & 0.611238 & $-0.458429$ & 2.166285\\
\hline
\end{tabular}
\end{table}

To examine the dependence of the computed parameters on the stopping section, we repeat the calculation with $R_{\mathrm{tol}}=10^{-6},10^{-7},10^{-8}$, keeping the initial displacement fixed at $10^{-8}$. The results are given in Table~\ref{tab:stopping-levels}; changing the initial displacement from $10^{-7}$ to $10^{-9}$ changes each computed root by less than $3\times10^{-12}$. These tests assess numerical sensitivity rather than provide rigorous error bounds.

\begin{table}[!htbp]
\centering
\tablecaptionspacing
\caption{Dependence of the computed matching parameter on the stopping level $R_{\mathrm{tol}}$, with initial displacement $10^{-8}$.}\label{tab:stopping-levels}
\footnotesize
\renewcommand{\arraystretch}{1.12}
\setlength{\tabcolsep}{5pt}
\setlength{\extrarowheight}{1pt}
\setlength{\arrayrulewidth}{0.4pt}
\begin{tabular}{c|c|c|c}
\hline
$R_{\mathrm{tol}}$ & $\chihat=0.25$ & $\chihat=0.50$ & $\chihat=0.75$\\
\hline
$10^{-6}$ & 0.533923381 & 0.572553212 & 0.611238472\\
\hline
$10^{-7}$ & 0.533922970 & 0.572552873 & 0.611238266\\
\hline
$10^{-8}$ & 0.533922928 & 0.572552839 & 0.611238245\\
\hline
\end{tabular}
\end{table}

\begin{figure}[!htbp]
\centering
\setlength{\belowcaptionskip}{0pt}
\includegraphics[width=\linewidth]{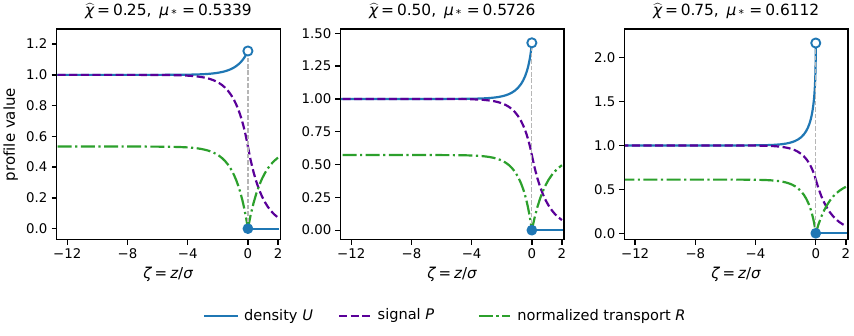}
\caption{Computed sharp wave profiles for $\chihat=0.25,0.50,0.75$, from left to right. Blue, purple, and green curves represent the density $U$, signal $P$, and scaled transport coefficient $R$, respectively. Open circles mark the reconstructed left limits, filled circles mark the value zero at the interfaces, and gray dashed segments indicate the jumps.}\label{fig:wave-profiles}
\end{figure}

Having determined the matching parameters, we reconstruct the interface values using \eqref{eq:wave-interface} and plot the resulting profiles in Fig.~\ref{fig:wave-profiles}. For $\chihat=0.75$, the reconstructed interface density is $2.166285$, compared with $2.165279$ at the stopping section, so the stability of the computed matching parameter and the accuracy of the density near the interface must be assessed separately.

\FloatBarrier

\subsection{Propagation of the matched sharp waves}

\begin{figure}[!htbp]
\centering
\setlength{\belowcaptionskip}{0pt}
\includegraphics[width=\linewidth]{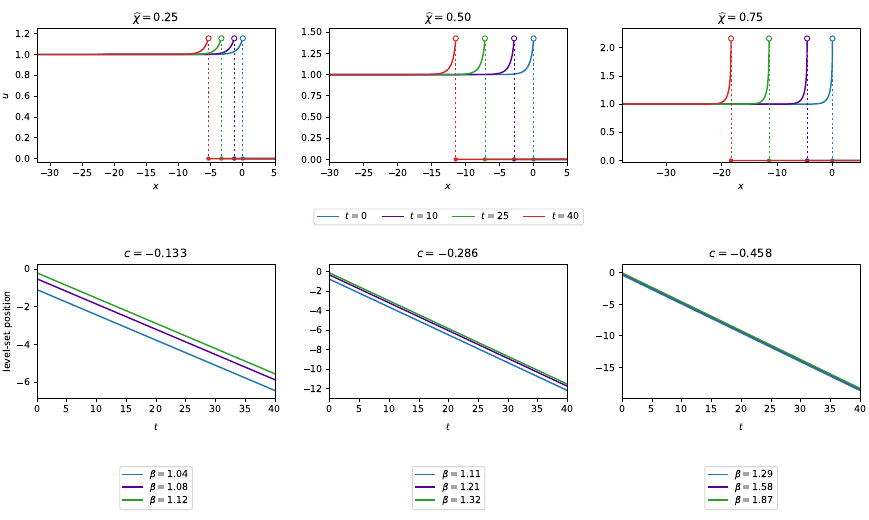}
\caption{Translation of the matched sharp profiles for $\chihat=0.25,0.50,0.75$, from left to right. The upper panels show the profiles at $t=0,10,25,40$ in blue, purple, green, and red, respectively. The lower panels show the trajectories in \eqref{eq:wave-levels}, with the corresponding values of $\beta_\vartheta$ given in the legends.}\label{fig:wave-translation}
\end{figure}

For an exact wave from Theorem~\ref{thm:sharp-wave}, the interface lies at $x=ct$. To compare its motion with positive levels of the occupied profile, choose
\begin{equation*}
\beta_\vartheta:=1+\vartheta\bigl(U(0^-)-1\bigr),\qquad \vartheta\in\left\{\frac{1}{4},\frac{1}{2},\frac{3}{4}\right\}.
\end{equation*}
Since $U$ is strictly increasing on the occupied side and approaches $1$ as $z$ tends to $-\infty$, each level determines a unique point $z_\vartheta<0$, and its position at time $t$ satisfies
\begin{equation}\label{eq:wave-levels}
U(z_\vartheta)=\beta_\vartheta,\qquad \xi_\vartheta(t)=ct+z_\vartheta.
\end{equation}
Thus all selected levels move with velocity $c<0$ and remain at fixed distances from the interface. Figure~\ref{fig:wave-translation} is obtained by translating the computed profiles according to \eqref{eq:wave-levels}, not by independently solving the time-dependent PDE.

\FloatBarrier

\subsection{Evolution from an initial front}

\begin{figure}[!htbp]
\centering
\includegraphics[width=0.95\linewidth]{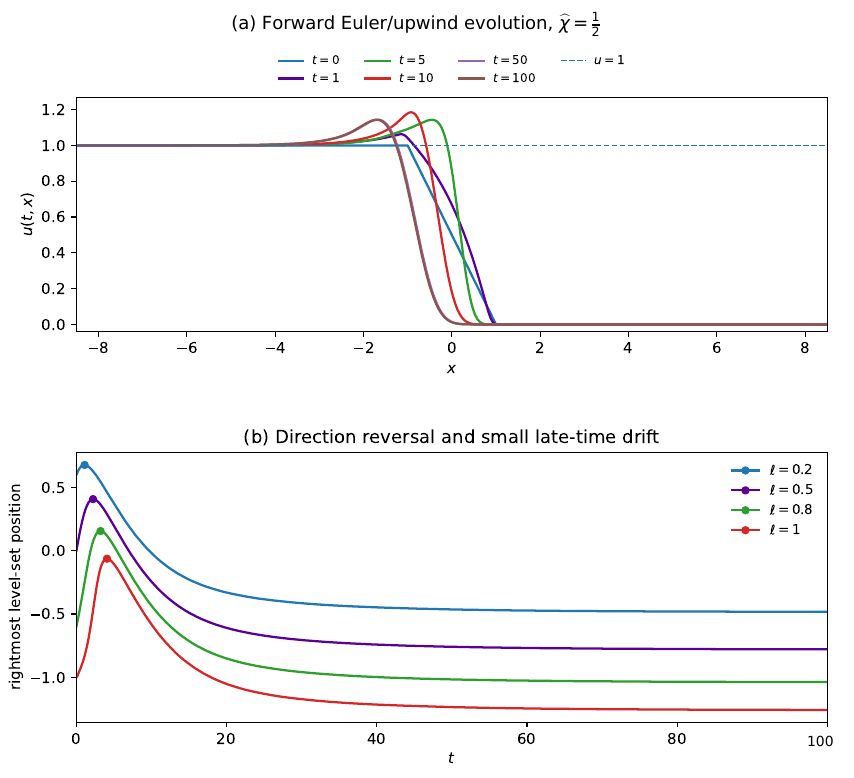}
\caption{Evolution from \eqref{eq:initial-front} with $\chihat=\frac{1}{2}$ and $\sigma=1$, computed on $[-100,100]$ with $N=4000$. The upper panel shows the density at $t=0,1,5,10,50,100$. The lower panel shows the rightmost numerical level positions for $\ell=0.2,0.5,0.8,1$, with dots marking their maxima. The dependence of the later positions on the mesh is reported in Table~\ref{tab:later-motion}.}
\label{fig:front-evolution}
\end{figure}

To examine evolution from data other than the constructed wave profiles, we numerically solve the Cauchy problem with $\chihat=\frac{1}{2}$ and $L=100$, starting from the initial front
\begin{equation}\label{eq:initial-front}
u_0(x)=
\begin{cases}
1,&x\leq-1,\\[1mm]
\frac{1-x}{2},&-1<x<1,\\[1mm]
0,&x\geq1.
\end{cases}
\end{equation}
For these data, Theorem~\ref{thm:global} gives a global solution with $\|u(t,\cdot)\|_{L^\infty}\leq2$. The reference computation uses $N=4000$ cells, with $\Delta x=\frac{2L}{N}=0.05$. To describe the motion of the density levels, we use the continuous representative of the solution and define
\begin{equation*}
\xi_\ell(t):=\sup\{x\in\R:u(t,x)\geq\ell\}, \qquad \ell\in\{0.2,0.5,0.8,1\},
\end{equation*}
so that $\xi_\ell(0)=1-2\ell$. The corresponding numerical positions, denoted by $\xi_{\ell,h}$, are obtained by linear interpolation between neighboring cell centers for $t>0$, with the exact initial positions used at $t=0$. Figure~\ref{fig:front-evolution} shows the development of densities above the carrying capacity and the initial motion of each selected positive level to the right, followed by motion to the left.

To distinguish this motion from that of the support boundary, consider the exact solution of the Cauchy problem on $\R$. Since positive values remain positive and zero values remain zero along characteristics, the right boundary associated with \eqref{eq:initial-front} is $b(t)=h(t,1)$, and the identity $u(t,x)=0$ for $x\geq b(t)$ gives
\begin{equation*}
b'(t)=\chi p_x\bigl(t,b(t)\bigr) =-\frac{\chi}{\sigma}p\bigl(t,b(t)\bigr)<0.
\end{equation*}
Thus the exact support boundary always moves to the left, although the computed level positions initially move to the right as the profile changes shape. To check whether this change in direction persists when the mesh is refined, the computation is repeated with $N=4000,8000,16000$. For each level, $t_{\mathrm{turn}}$ is the computed time at which $\xi_{\ell,h}$ reaches its maximum over the accepted time steps, and $\xi_{\mathrm{turn}}$ is the corresponding position. The values in Table~\ref{tab:turning-points} show that the initial motion to the right followed by motion to the left occurs on all three meshes.

\begin{table}[!htbp]
\centering
\tablecaptionspacing
\caption{Turning times and positions under spatial mesh refinement.}
\label{tab:turning-points}
\footnotesize
\renewcommand{\arraystretch}{1.12}
\setlength{\tabcolsep}{2.5pt}
\setlength{\extrarowheight}{1pt}
\setlength{\arrayrulewidth}{0.4pt}
\begin{tabular}{c|c|c|c|c|c|c|c|c}
\hline
\multirow{2}{*}{$N$} & \multicolumn{2}{c|}{$\ell=0.2$} & \multicolumn{2}{c|}{$\ell=0.5$} & \multicolumn{2}{c|}{$\ell=0.8$} & \multicolumn{2}{c}{$\ell=1$} \\
\cline{2-9}
& $t_{\mathrm{turn}}$ & $\xi_{\mathrm{turn}}$ & $t_{\mathrm{turn}}$ & $\xi_{\mathrm{turn}}$ & $t_{\mathrm{turn}}$ & $\xi_{\mathrm{turn}}$ & $t_{\mathrm{turn}}$ & $\xi_{\mathrm{turn}}$ \\
\hline
4000 & 1.100 & 0.6784 & 2.215 & 0.4082 & 3.214 & 0.1558 & 4.076 & $-0.0626$ \\
\hline
8000 & 1.000 & 0.6749 & 2.161 & 0.4037 & 3.107 & 0.1549 & 3.988 & $-0.0553$ \\
\hline
16000 & 0.979 & 0.6732 & 2.134 & 0.4016 & 3.112 & 0.1549 & 3.959 & $-0.0508$ \\
\hline
\end{tabular}
\end{table}

Computations on $[-80,80]$, $[-100,100]$, and $[-120,120]$ with fixed spacing $\Delta x=0.05$ give the same turning data to the displayed precision. To examine the subsequent motion, we also compare the positions at $t=100$ and the slopes obtained by least-squares fitting over the accepted time steps with $70\leq t\leq100$, as reported for $\ell=0.5$ in Table~\ref{tab:later-motion}.

\begin{table}[!htbp]
\centering
\tablecaptionspacing
\caption{Dependence of the later level positions and fitted slopes on the spatial mesh for $\ell=0.5$.}\label{tab:later-motion}
\footnotesize
\renewcommand{\arraystretch}{1.12}
\setlength{\tabcolsep}{5pt}
\setlength{\extrarowheight}{1pt}
\setlength{\arrayrulewidth}{0.4pt}
\begin{tabular}{c|c|c|c}
\hline
$N$ & $\Delta x$ & $\xi_{0.5,h}(100)$ & Fitted slope on $[70,100]$ \\
\hline
4000 & 0.0500 & $-0.779283$ & $-1.79066\times10^{-4}$ \\
\hline
8000 & 0.0250 & $-1.437343$ & $-8.57126\times10^{-4}$ \\
\hline
16000 & 0.0125 & $-2.062784$ & $-1.86398\times10^{-3}$ \\
\hline
\end{tabular}
\end{table}

The later positions and fitted slopes remain sensitive to the mesh, so the nearly horizontal trajectories in Fig.~\ref{fig:front-evolution} establish neither an asymptotic propagation speed nor convergence to a stationary front. These computations also do not establish convergence to the traveling waves in Theorem~\ref{thm:sharp-wave}.

\FloatBarrier

\section{The Cauchy Problem}\label{sec:cauchy}

We now prove the main results for the Cauchy problem, starting with local existence, uniqueness, and continuation before turning to global bounds and the growth of solutions with compactly supported initial data.

\subsection{Local existence, uniqueness, and continuation}

For a bounded density $v$, the convolution formula for $p_v:=\rho*v$ and \eqref{eq:pressure-identity}, applied to $v$ and $p_v$, give
\begin{equation}\label{eq:pressure-bounds}
\|p_v\|_{L^\infty}\leq\|v\|_{L^\infty},\qquad \|(p_v)_x\|_{L^\infty}\leq\frac{1}{\sigma}\|v\|_{L^\infty},\qquad \|(p_v)_{xx}\|_{L^\infty}\leq\frac{2}{\sigma^2}\|v\|_{L^\infty}.
\end{equation}
Thus the velocity is bounded and Lipschitz continuous in space whenever the density is bounded. The following lemma will be used to recover time continuity after a change of spatial variables.

\begin{lemma}\label{lem:weighted-composition}
For $\eta>0$ and increasing bijections $\psi_n:\R\to\R$ satisfying
\begin{equation*}
\sup_n\bigl(\Lip\psi_n+\Lip\psi_n^{-1}\bigr)<\infty,\qquad \lim_{n\to\infty}\|\psi_n-\mathrm{Id}\|_{L^\infty}=0,
\end{equation*}
every $f\in L^1_\eta(\R)$ satisfies
\begin{equation*}
\lim_{n\to\infty}\|f\circ\psi_n-f\|_{L^1_\eta}=0,
\end{equation*}
where $\Lip$ denotes the Lipschitz constant and $\mathrm{Id}(x)=x$ is the identity map.
\end{lemma}
\begin{proof}
Since $\|\psi_n-\mathrm{Id}\|_{L^\infty}\leq1$ for all sufficiently large $n$, the inequality $\bigl||\psi_n(x)|-|x|\bigr|\leq1$, a change of variables, and the uniform bound for $\Lip(\psi_n^{-1})$ give
\begin{equation*}
\|g\circ\psi_n\|_{L^1_\eta}\leq C\|g\|_{L^1_\eta},\qquad g\in L^1_\eta(\R),
\end{equation*}
for all sufficiently large $n$, with $C$ independent of $n$. Given $\varepsilon>0$, choose $g\in C_c(\R)$ with $\|f-g\|_{L^1_\eta}<\varepsilon$ to obtain
\begin{equation*}
\|f\circ\psi_n-f\|_{L^1_\eta}\leq(C+1)\varepsilon+\|g\circ\psi_n-g\|_{L^1_\eta}.
\end{equation*}
The last term tends to zero by uniform continuity of $g$ and the normalization of the weight, and letting $\varepsilon$ decrease to zero proves the assertion.
\end{proof}

Using these composition estimates, the next proposition constructs local integrated solutions by adapting the characteristic method of Fu, Griette, and Magal~\cite{ref10}.

\begin{proposition}\label{prop:local-construction}
For $\eta>0$ and $u_0\in L^\infty_+(\R)$, there exists $T>0$, depending only on $\chi,\sigma$ and an upper bound for $\|u_0\|_{L^\infty}$, such that the Cauchy problem \eqref{eq:density}--\eqref{eq:pressure} with \eqref{eq:initial-data} admits a unique integrated solution on $[0,T]$. The local solution operators satisfy the composition property, and the solution extends uniquely to a maximal interval $[0,T_{\max})$.
\end{proposition}
\begin{proof}
The fixed point argument is carried out for the density along characteristics and the signal; the convolution relation and time continuity in the weighted space are then verified for the resulting density.

\noindent\textbf{Step 1.} \textit{Definition of the fixed point map.} Set $M_0=\|u_0\|_{L^\infty}$ and introduce
\begin{equation*}
X_T=C\bigl([0,T];L^\infty(\R)\bigr),\qquad Y_T=C\bigl([0,T];W^{1,\infty}(\R)\bigr),
\end{equation*}
with product norm $\|(w,p)\|_T=\|w\|_{X_T}+\|p\|_{Y_T}$, where $W^{1,\infty}(\R)$ is equipped with $\|p\|_{L^\infty}+\|p_x\|_{L^\infty}$. Choose
\begin{equation*}
R>1+\left(1+\frac{1}{\sigma}\right)M_0,\qquad K>1+\frac{2M_0}{\sigma^2},
\end{equation*}
and define $Z_T\subset X_T\times Y_T$ by
\begin{equation}\label{eq:fp-set}
\begin{gathered}
w\geq0,\quad p\geq0,\quad w(0,\cdot)=u_0,\quad p(0,\cdot)=\rho*u_0,\\
\|w\|_{X_T}\leq R,\quad \|p\|_{Y_T}\leq R,\quad \sup_{0\leq t\leq T}\Lip\bigl(p_x(t,\cdot)\bigr)\leq K.
\end{gathered}
\end{equation}
The set $Z_T$ is closed in $X_T\times Y_T$ and contains $(u_0,\rho*u_0)$, regarded as constant in time, so it is nonempty and complete under the metric induced by $\|\cdot\|_T$.

For $(w,p)\in Z_T$, let $h_p$ solve \eqref{eq:characteristics} with the candidate signal $p$. The bounded Lipschitz velocity gives an increasing flow on $\R$ whose spatial maps and inverses are Lipschitz continuous, with
\begin{equation*}
e^{-\chi KT}\leq\partial_xh_p(t,x)\leq e^{\chi KT},\qquad |h_p(t,x)-x|\leq\chi RT,
\end{equation*}
where the derivative bounds hold for every $t\in[0,T]$ and almost every $x\in\R$. For two candidate signal profiles $p$ and $\bar p$, Gronwall's inequality gives
\begin{equation}\label{eq:flow-difference}
\|h_p-h_{\bar p}\|_{L^\infty([0,T]\times\R)}\leq\chi Te^{\chi KT}\|p_x-\bar p_x\|_{C([0,T];L^\infty)}.
\end{equation}

To define the signal component, introduce
\begin{equation*}
r_w(t,x):=u_0(x)\exp\!\left\{\int_0^t[1-w(s,x)]\,\dd s\right\}.
\end{equation*}
The map $\mathcal T=(\mathcal T_1,\mathcal T_2)$ is given by
\begin{align}\label{eq:fixed-point-density}
\mathcal T_1(w,p)(t,x)&=u_0(x)\exp\!\left\{\int_0^t\bigl[1-\chihat p(s,h_p(s,x))-(1-\chihat)w(s,x)\bigr]\,\dd s\right\},\\
\label{eq:fixed-point-pressure}
\mathcal T_2(w,p)(t,y)&=\int_\R\rho\bigl(y-h_p(t,x)\bigr)r_w(t,x)\,\dd x.
\end{align}
The function $w$ represents the candidate density along characteristics; at the fixed point, the identities below give $w(t,x)=u(t,h_p(t,x))$.

\noindent\textbf{Step 2.} \textit{Invariance of $Z_T$.} Write $(\widetilde w,\widetilde p)=\mathcal T(w,p)$. Since $0\leq w,p\leq R$, the defining formulas give
\begin{equation*}
0\leq\widetilde w\leq M_0e^{(1+|1-\chihat|R)T},\qquad 0\leq r_w\leq M_0e^T,
\end{equation*}
and $\widetilde w\in X_T$. The change of variables $y=h_p(t,x)$ defines a nonnegative bounded density by
\begin{equation*}
\bar u(t,h_p(t,x)):=\frac{r_w(t,x)}{\partial_xh_p(t,x)}\leq M_0e^{(1+\chi K)T}\quad\text{for almost every }x.
\end{equation*}
Consequently, \eqref{eq:fixed-point-pressure} gives $\widetilde p=\rho*\bar u$, and \eqref{eq:pressure-bounds} yields
\begin{equation*}
\|\widetilde p(t)\|_{W^{1,\infty}}\leq\left(1+\frac{1}{\sigma}\right)M_0e^{(1+\chi K)T},\qquad \|\widetilde p_{yy}(t)\|_{L^\infty}\leq\frac{2M_0}{\sigma^2}e^{(1+\chi K)T}.
\end{equation*}

To prove time continuity and later estimate differences between candidate signal profiles, we use a change of variables and a bounded variation estimate to obtain, for $f\in BV(\R)\cap L^1(\R)$,
\begin{equation}\label{eq:kernel-flow}
\begin{aligned}
\int_\R|f(y-h_p(t,x))|\,\dd x&\leq e^{\chi KT}\|f\|_{L^1},\\
\int_\R|f(y-h_p(t,x))-f(y-h_{\bar p}(s,x))|\,\dd x&\leq2e^{\chi KT}\|h_p(t)-h_{\bar p}(s)\|_{L^\infty}|Df|(\R),
\end{aligned}
\end{equation}
where $|Df|(\R)$ is the total variation of the distributional derivative of $f$, and the second estimate follows by integrating $|Df|$ between the two arguments and applying Fubini's theorem. For a fixed candidate pair,
\begin{equation*}
\|r_w(t)-r_w(s)\|_{L^\infty}\leq M_0e^T(1+R)|t-s|,\qquad \|h_p(t)-h_p(s)\|_{L^\infty}\leq\chi R|t-s|.
\end{equation*}
Applying \eqref{eq:kernel-flow} to $\rho$ and $\rho'$, both of which belong to $BV(\R)\cap L^1(\R)$, proves $\|\widetilde p(t)-\widetilde p(s)\|_{W^{1,\infty}}\leq C|t-s|$, hence $\widetilde p\in Y_T$. The initial values are preserved by \eqref{eq:fixed-point-density}--\eqref{eq:fixed-point-pressure}, and the strict choices of $R,K$ ensure all remaining conditions in \eqref{eq:fp-set} for sufficiently small $T$; therefore $\mathcal T(Z_T)\subset Z_T$.

\noindent\textbf{Step 3.} \textit{Contraction property of $\mathcal T$.} For $(w,p),(\bar w,\bar p)\in Z_T$, one has
\begin{equation*}
|p(t,h_p(t,x))-\bar p(t,h_{\bar p}(t,x))|\leq R|h_p(t,x)-h_{\bar p}(t,x)|+\|p(t)-\bar p(t)\|_{L^\infty}.
\end{equation*}
Together with \eqref{eq:flow-difference} and the mean value theorem applied to the exponential in \eqref{eq:fixed-point-density}, this gives
\begin{equation}\label{eq:density-contraction}
\|\mathcal T_1(w,p)-\mathcal T_1(\bar w,\bar p)\|_{X_T}\leq CT\|(w,p)-(\bar w,\bar p)\|_T,\qquad 0<T\leq1,
\end{equation}
where $C$ depends on $R,K,\chi,\sigma$ but not on $T$. Similarly,
\begin{equation*}
\|r_w-r_{\bar w}\|_{L^\infty([0,T]\times\R)}\leq M_0e^TT\|w-\bar w\|_{X_T},
\end{equation*}
so \eqref{eq:kernel-flow}, applied to \eqref{eq:fixed-point-pressure} and its spatial derivative, yields
\begin{equation}\label{eq:pressure-contraction}
\|\mathcal T_2(w,p)-\mathcal T_2(\bar w,\bar p)\|_{Y_T}\leq CT\|(w,p)-(\bar w,\bar p)\|_T.
\end{equation}
After decreasing $T$, estimates \eqref{eq:density-contraction}--\eqref{eq:pressure-contraction} make $\mathcal T$ a contraction on $Z_T$, and Banach's fixed point theorem gives a unique fixed point $(w,p)$.

\noindent\textbf{Step 4.} \textit{Coupling and uniqueness.} At the fixed point, write $h=h_p$ and let $J(t,x)=\partial_xh(t,x)$ be the spatial Jacobian. The spatial derivative $J$ exists for almost every label and admits an absolutely continuous representative in time for almost every such label. The change of variables in Step~2 gives $p=\rho*\bar u$ and $\bar u(t,h(t,x))J(t,x)=r_w(t,x)$, so
\begin{equation*}
\partial_tJ=\chihat p(t,h(t,x))J-\chihat r_w,\qquad \partial_tr_w=(1-w)r_w.
\end{equation*}
Differentiating \eqref{eq:fixed-point-density} at the fixed point and combining these identities gives
\begin{equation*}
\partial_t(r_w-wJ)=\bigl[1-(1-\chihat)w\bigr](r_w-wJ),\qquad (r_w-wJ)(0,x)=0.
\end{equation*}
The bounded coefficient implies $r_w=wJ$, and hence the density $u(t,y):=w(t,h(t,\cdot)^{-1}(y))$ equals $\bar u$ and satisfies $p=\rho*u$. In particular,
\begin{equation}\label{eq:lagrangian-mass}
u(t,h(t,x))J(t,x)=u_0(x)\exp\!\left\{\int_0^t[1-u(s,h(s,x))]\,\dd s\right\}.
\end{equation}
This argument does not divide by $u_0$ and remains valid where the initial density vanishes.

Conversely, for any integrated solution on $[0,S]$, boundedness and \eqref{eq:characteristic-density} imply
\begin{equation*}
\|u(t,h(t,\cdot))-u(s,h(s,\cdot))\|_{L^\infty}\leq C|t-s|,\qquad s,t\in[0,S].
\end{equation*}
The Jacobian equation gives \eqref{eq:lagrangian-mass}, and changing variables in $p=\rho*u$ gives \eqref{eq:fixed-point-pressure} with $w(t,x)=u(t,h(t,x))$. The estimates in \eqref{eq:kernel-flow} then imply $p\in C([0,S];W^{1,\infty}(\R))$, so this pair satisfies both fixed point identities. The preceding continuity estimate and the fact that the flow is onto and preserves null sets also give $\|u(t,\cdot)\|_{L^\infty}\to M_0$ as $t\to0^+$. The strict choices of $R,K$ therefore place the pair in $Z_T$ after restricting to a sufficiently short interval, proving uniqueness; the same argument applies after any time translation.

The characteristic identities also imply the original transport equation in distributions. For $\varphi\in C_c^1([0,T)\times\R)$, the product rule gives
\begin{equation*}
\frac{\dd}{\dd t}\bigl[r_w(t,x)\varphi(t,h(t,x))\bigr]=r_w(t,x)\bigl[\varphi_t+\chi p_x\varphi_x+(1-u)\varphi\bigr](t,h(t,x)).
\end{equation*}
The compact support of $\varphi$ and the bounded displacement of $h$ justify integration in $x,t$; using \eqref{eq:lagrangian-mass}, changing variables, and renaming the spatial variable yields
\begin{equation*}
\int_0^T\!\int_\R\bigl[u\varphi_t+\chi up_x\varphi_x+u(1-u)\varphi\bigr]\,\dd x\,\dd t+\int_\R u_0(x)\varphi(0,x)\,\dd x=0.
\end{equation*}
Thus every integrated solution satisfies \eqref{eq:density}--\eqref{eq:pressure} distributionally with its given initial value.

\noindent\textbf{Step 5.} \textit{Time continuity and extension.} For fixed $s\in[0,T]$, set $\psi_{t,s}=h(s,\cdot)\circ h(t,\cdot)^{-1}$. The representation of $u$ gives
\begin{equation*}
u(t,\cdot)-u(s,\cdot)=[w(t,\cdot)-w(s,\cdot)]\circ h(t,\cdot)^{-1}+u(s,\cdot)\circ\psi_{t,s}-u(s,\cdot).
\end{equation*}
The first term tends to zero in $L^1_\eta$ because its weighted norm is bounded by $\|w(t)-w(s)\|_{L^\infty}$. The maps $\psi_{t,s}$ and their inverses have uniform Lipschitz bounds and $\psi_{t,s}\to\mathrm{Id}$ uniformly as $t\to s$, so Lemma~\ref{lem:weighted-composition} controls the second term and proves $u\in C([0,T];L^1_\eta(\R))$. All conditions in Definition~\ref{def:integrated-solution} now hold. Since the equation does not depend explicitly on time, uniqueness gives the composition property, and the local existence time, chosen uniformly for initial data with a common $L^\infty$ bound, permits extension to a unique maximal interval.
\end{proof}

Proposition~\ref{prop:local-construction} provides the unique maximal solution, so it remains to prove the continuation criterion in Theorem~\ref{thm:local-existence}.

\begin{proof}[Proof of Theorem~\ref{thm:local-existence}]
Suppose that $T_{\max}<\infty$ and
\begin{equation*}
\int_0^{T_{\max}}\|u(t,\cdot)\|_{L^\infty}\,\dd t<\infty.
\end{equation*}
Since $p\geq0$, integration of \eqref{eq:characteristic-density} gives, for almost every label $x$,
\begin{equation*}
0\leq u(t,h(t,x))\leq u_0(x)\exp\!\left(t+|1-\chihat|\int_0^t\|u(s,\cdot)\|_{L^\infty}\,\dd s\right).
\end{equation*}
The flow is onto, so the assumed finite integral gives a uniform bound for $\|u(t,\cdot)\|_{L^\infty}$ on $[0,T_{\max})$. Proposition~\ref{prop:local-construction} then provides a common positive existence time for solutions restarted at any $t_0<T_{\max}$; choosing $t_0$ sufficiently close to $T_{\max}$ and using uniqueness extends the solution beyond $T_{\max}$, a contradiction. This proves the integral divergence in \eqref{eq:continuation-criterion}. To prove the second assertion, suppose that $\|u(t,\cdot)\|_{L^\infty}$ does not tend to $+\infty$ as $t\to T_{\max}^-$. Then there exist $M>0$ and times $t_n\to T_{\max}^-$ such that $\|u(t_n,\cdot)\|_{L^\infty}\leq M$. By Proposition~\ref{prop:local-construction}, solutions starting from $u(t_n,\cdot)$ exist for a common positive time depending only on $M$, $\chi$, and $\sigma$. For sufficiently large $n$, restarting at $t_n$ therefore extends the original solution beyond $T_{\max}$, which is impossible. Hence the norm tends to $+\infty$, as stated.
\end{proof}

We next combine this continuation criterion with bounds along characteristics to prove the global existence result in Theorem~\ref{thm:global}.

\begin{proof}[Proof of Theorem~\ref{thm:global}]
For $0<\chihat<1$ and $0\leq t<T_{\max}$, nonnegativity of $p$ and \eqref{eq:characteristic-density} give
\begin{equation*}
\frac{\dd}{\dd t}u(t,h(t,x))\leq u(t,h(t,x))\bigl[1-(1-\chihat)u(t,h(t,x))\bigr],
\end{equation*}
so comparison with the logistic equation gives \eqref{eq:uniform-bound}. At $\chihat=1$, the same identity gives
\begin{equation*}
\frac{\dd}{\dd t}u(t,h(t,x))=u(t,h(t,x))\bigl[1-p(t,h(t,x))\bigr]\leq u(t,h(t,x)),
\end{equation*}
which yields \eqref{eq:critical-upper-bound}. If $T_{\max}$ were finite, either estimate would bound the density uniformly on $[0,T_{\max})$, contradicting the continuation criterion in Theorem~\ref{thm:local-existence}. Thus $T_{\max}=\infty$, and \eqref{eq:uniform-bound}--\eqref{eq:critical-upper-bound} hold for all $t\geq0$.
\end{proof}

\subsection{Mass and signal estimates}

The following mass estimate controls the signal and its spatial derivative in terms of the initial total mass.

\begin{lemma}\label{lem:mass-pressure}
For $u_0\in C_b^1(\R)\cap L^1(\R)$ satisfying $u_0\geq0$, the corresponding solution satisfies, for $0<t<T_{\max}$,
\begin{equation}\label{eq:mass-identity}
\frac{\dd}{\dd t}\int_\R u(t,x)\,\dd x=\int_\R u(t,x)\,\dd x-\int_\R u(t,x)^2\,\dd x,
\end{equation}
and
\begin{equation}\label{eq:mass-bound}
\int_\R u(t,x)\,\dd x\leq e^t\|u_0\|_{L^1},
\end{equation}
which also gives, for every $x\in\R$,
\begin{equation}\label{eq:mass-pressure-bounds}
0\leq p(t,x)\leq\frac{e^t}{2\sigma}\|u_0\|_{L^1},\qquad |p_x(t,x)|\leq\frac{e^t}{2\sigma^2}\|u_0\|_{L^1}.
\end{equation}
\end{lemma}
\begin{proof}
Fix $T<T_{\max}$ and assume $u_0\in C_b^1(\R)$. First, with the signal of the integrated solution held fixed, continuous dependence on the initial label in the scalar equation \eqref{eq:characteristic-density} gives a continuous representative of $u(t,h(t,x))$, and hence of $u$. Equation~\eqref{eq:pressure-identity} then makes $p_{xx}$ continuous, so the flow is continuously differentiable with respect to its label. Differentiating the scalar equation along characteristics with respect to the initial label, or equivalently using difference quotients, and using $\chi p_{xx}=\chihat(p-u)$ gives $u(t,\cdot)\in C_b^1(\R)$ for $t\in[0,T]$ and the identity
\begin{equation*}
\begin{aligned}
\frac{\dd}{\dd t}u_x(t,h(t,x))&=\bigl[1-2\chihat p(t,h(t,x))+(3\chihat-2)u(t,h(t,x))\bigr]u_x(t,h(t,x))\\
&\quad-\chihat u(t,h(t,x))p_x(t,h(t,x)).
\end{aligned}
\end{equation*}
The coefficients and forcing are bounded on each compact interval in $[0,T_{\max})$, so Gronwall's inequality propagates this regularity. In particular, \eqref{eq:characteristic-density} holds along every characteristic for these data.

For the Jacobian $J$ in the local construction, \eqref{eq:lagrangian-mass} gives
\begin{equation*}
0\leq u(t,h(t,x))J(t,x)\leq e^tu_0(x).
\end{equation*}
For $0<T<T_{\max}$, differentiating \eqref{eq:lagrangian-mass} gives
\begin{equation*}
\partial_t\bigl[u(t,h(t,x))J(t,x)\bigr]=u(t,h(t,x))J(t,x)\bigl[1-u(t,h(t,x))\bigr],
\end{equation*}
whose right-hand side is bounded by $e^T\bigl(1+\sup_{0\leq s\leq T}\|u(s)\|_{L^\infty}\bigr)u_0(x)$ in absolute value. Differentiation under the integral is therefore justified by dominated convergence, and the change of variables $y=h(t,x)$ gives \eqref{eq:mass-identity}; Gronwall's inequality then gives \eqref{eq:mass-bound}. Finally, \eqref{eq:mass-pressure-bounds} follows from $p=\rho*u$ and
\begin{equation*}
0\leq\rho(x)\leq\frac{1}{2\sigma},\qquad |\rho'(x)|\leq\frac{1}{2\sigma^2}\quad\text{for almost every }x\in\R.
\tag*{\proofbox}\global\logofalse
\end{equation*}
\end{proof}

\subsection{Support contraction and the signal integral}\label{sec:support-pressure}

For compactly supported initial data, we use support contraction to bound the time integral of the signal, which will yield both conclusions in Theorem~\ref{thm:compact-data}.

\begin{lemma}\label{lem:support-pressure}
For $u_0$ as in Theorem~\ref{thm:compact-data}, define
\begin{equation*}
a(t):=h(t,\inf\supp u_0),\qquad b(t):=h(t,\sup\supp u_0),\qquad L(t):=b(t)-a(t).
\end{equation*}
For $0\leq t<T_{\max}$, the support lies in $[a(t),b(t)]$, with $a'(t)>0>b'(t)$, and
\begin{equation}\label{eq:accumulated-pressure}
\chihat\int_0^t\|p(s,\cdot)\|_{L^\infty}\,\dd s\leq e^{\frac{L_0}{2\sigma}}-e^{\frac{L(t)}{2\sigma}}\leq K_0,
\end{equation}
where $L_0,K_0$ are defined in Theorem~\ref{thm:compact-data}.
\end{lemma}
\begin{proof}
The regularity established in the proof of Lemma~\ref{lem:mass-pressure} allows us to use \eqref{eq:characteristic-density} along every characteristic. Positive values therefore remain positive and zero values remain zero, so $\supp u(t,\cdot)=h(t,\supp u_0)$ and $[a(t),b(t)]$ is its smallest containing interval, with $L(t)>0$. Since the density vanishes outside this interval, the exponential kernel gives
\begin{equation*}
p_x(t,a(t))=\frac{p(t,a(t))}{\sigma},\qquad p_x(t,b(t))=-\frac{p(t,b(t))}{\sigma},
\end{equation*}
and hence
\begin{equation*}
a'(t)=\frac{\chi}{\sigma}p(t,a(t))>0,\qquad b'(t)=-\frac{\chi}{\sigma}p(t,b(t))<0.
\end{equation*}
The signs are strict because $\rho$ is positive and the solution remains nonzero. With total mass $m(t):=\int_\R u(t,y)\,\dd y$, the arithmetic--geometric mean inequality yields
\begin{equation*}
\begin{aligned}
p(t,a(t))+p(t,b(t))&=\frac{1}{2\sigma}\int_{a(t)}^{b(t)}\left[e^{-\frac{y-a(t)}{\sigma}}+e^{-\frac{b(t)-y}{\sigma}}\right]u(t,y)\,\dd y\\
&\geq\frac{m(t)}{\sigma}e^{-\frac{L(t)}{2\sigma}}.
\end{aligned}
\end{equation*}
Combining the endpoint velocities with $\|p(t)\|_{L^\infty}\leq\frac{m(t)}{2\sigma}$ gives
\begin{equation*}
-\frac{\dd}{\dd t}e^{\frac{L(t)}{2\sigma}}=\frac{\chi}{2\sigma^2}e^{\frac{L(t)}{2\sigma}}\bigl[p(t,a(t))+p(t,b(t))\bigr]\geq\frac{\chihat m(t)}{2\sigma}\geq\chihat\|p(t)\|_{L^\infty}.
\end{equation*}
Integration over $[0,t]$, using $L(0)=L_0$ and $L(t)>0$, proves \eqref{eq:accumulated-pressure}.
\end{proof}

\subsection{Finite-time blow-up and exponential growth}\label{sec:compact-blowup}

We now combine the signal integral estimate in Lemma~\ref{lem:support-pressure} with the density equation along characteristics, \eqref{eq:characteristic-density}, to prove Theorem~\ref{thm:compact-data}.

\begin{proof}[Proof of Theorem~\ref{thm:compact-data}]
Define the accumulated signal along a characteristic by
\begin{equation*}
B(t,x):=\chihat\int_0^t p(s,h(s,x))\,\dd s,\qquad x\in\R,\quad0\leq t<T_{\max}.
\end{equation*}
Lemma~\ref{lem:support-pressure} gives
\begin{equation}\label{eq:characteristic-pressure-bound}
0\leq B(t,x)\leq K_0,\qquad x\in\R,\quad0\leq t<T_{\max}.
\end{equation}

For $\chihat>1$ and a label $x$ with $u_0(x)>0$, positivity along the flow allows \eqref{eq:characteristic-density} to be written as
\begin{equation*}
\frac{\dd}{\dd t}\frac{1}{u(t,h(t,x))}=\frac{-1+\chihat p(t,h(t,x))}{u(t,h(t,x))}-(\chihat-1).
\end{equation*}
We remark that
\begin{align*}
\frac{\dd}{\dd t}\left(\frac{e^{t-B(t,x)}}{u(t,h(t,x))}\right)
&=e^{t-B(t,x)}\left[\frac{1-\chihat p(t,h(t,x))}{u(t,h(t,x))}+\frac{\dd}{\dd t}\frac{1}{u(t,h(t,x))}\right]\\
&=-(\chihat-1)e^{t-B(t,x)},
\end{align*}
which, upon integration from $0$ to $t$, yields
\begin{equation*}
\frac{e^{t-B(t,x)}}{u(t,h(t,x))}=\frac{1}{u_0(x)}-(\chihat-1)\int_0^t e^{s-B(s,x)}\,\dd s.
\end{equation*}
Since \eqref{eq:characteristic-pressure-bound} bounds the integral below by $e^{-K_0}(e^t-1)$, choosing $x_0$ with $u_0(x_0)=\|u_0\|_{L^\infty}>0$ gives
\begin{equation*}
0<\frac{1}{\|u_0\|_{L^\infty}}-(\chihat-1)e^{-K_0}(e^t-1),\qquad0\leq t<T_{\max}.
\end{equation*}
This inequality forces $t<\log\left(1+\frac{e^{K_0}}{(\chihat-1)\|u_0\|_{L^\infty}}\right)$ for every $t<T_{\max}$. Taking the supremum gives \eqref{eq:compact-time-bound}, and the continuation criterion in Theorem~\ref{thm:local-existence} yields finite-time blow-up.

For $\chihat=1$, Theorem~\ref{thm:global} gives $T_{\max}=\infty$, and direct integration of \eqref{eq:characteristic-density} gives $u(t,h(t,x))=u_0(x)e^{t-B(t,x)}$. Thus \eqref{eq:characteristic-pressure-bound} implies
\begin{equation*}
e^{-K_0}e^tu_0(x)\leq u(t,h(t,x))\leq e^tu_0(x),\qquad t\geq0,\quad x\in\R.
\end{equation*}
Taking suprema and using that $h(t,\cdot)$ is onto proves \eqref{eq:critical-growth}; taking logarithms, dividing by $t$, and letting $t\to\infty$ gives the stated growth rate.
\end{proof}

The mass estimate in Lemma~\ref{lem:mass-pressure} gives another way to control the signal, leading to the alternative bound in Proposition~\ref{prop:mass-time-bound}.

\begin{proof}[Proof of Proposition~\ref{prop:mass-time-bound}]
Suppose that $T_{\max}>T_a(u_0,x_0)$. Lemma~\ref{lem:mass-pressure} and \eqref{eq:small-mass-condition} give
\begin{equation*}
\chihat p(t,h(t,x_0))\leq\frac{\chihat e^{T_a(u_0,x_0)}}{2\sigma}\|u_0\|_{L^1}\leq1-a,\qquad0\leq t\leq T_a(u_0,x_0).
\end{equation*}
Equation~\eqref{eq:characteristic-density} therefore gives
\begin{equation*}
\frac{\dd}{\dd t}u(t,h(t,x_0))\geq u(t,h(t,x_0))\bigl[a+(\chihat-1)u(t,h(t,x_0))\bigr],
\end{equation*}
and scalar comparison yields
\begin{equation*}
u(t,h(t,x_0))\geq\frac{au_0(x_0)e^{at}}{a+(\chihat-1)u_0(x_0)(1-e^{at})},\qquad0\leq t<T_a(u_0,x_0).
\end{equation*}
The right-hand side diverges as $t\to T_a(u_0,x_0)^-$, contradicting the boundedness of the solution on $[0,T_a(u_0,x_0)]$ when $T_{\max}>T_a(u_0,x_0)$.
\end{proof}

\section{Sharp Traveling Waves}\label{sec:waves}

To prove Theorem~\ref{thm:sharp-wave}, we follow an unstable branch from the occupied equilibrium to the first zero of the transport coefficient. Endpoint estimates and continuous dependence then allow us to match the signal with its continuation into the empty region, after which we verify the integrated solution properties.

\subsection{The unstable branch and its endpoint}

Fix $0<\chihat<1$ and use the rescaling \eqref{eq:wave-rescaling} and equations~\eqref{eq:profile-ode}, with tildes omitted. For $\mu\in(0,1)$, the occupied equilibrium is $(1,1,\mu)$; set
\begin{equation*}
G(U,P):=1-\chihat P-(1-\chihat)U.
\end{equation*}
The first equation in \eqref{eq:profile-ode} is therefore $\chihat R U_\zeta=UG(U,P)$, and the vector field is smooth on $R>0$. We first identify a local branch along which the density increases.

\begin{lemma}\label{lem:unstable-branch}
For every $\mu\in(0,1)$, the equilibrium $(1,1,\mu)$ has a one-dimensional unstable manifold with a local branch that enters the following region as $\zeta$ increases:
\begin{equation}\label{eq:invariant-region}
\Omega_\mu:=\{(U,P,R)\in\R^3:U>1,\ P<1,\ 0<R<\mu,\ G(U,P)>0\}.
\end{equation}
\end{lemma}
\begin{proof}
The Jacobian of \eqref{eq:profile-ode} at $(1,1,\mu)$ is
\begin{equation*}
\begin{pmatrix}
-\frac{1-\chihat}{\chihat\mu}&-\frac{1}{\mu}&0\\
0&0&1\\
-1&1&0
\end{pmatrix},
\end{equation*}
whose eigenvalues are the roots of
\begin{equation*}
\Pi_\mu(\lambda):=\chihat\mu\lambda^3+(1-\chihat)\lambda^2-\chihat\mu\lambda-1.
\end{equation*}
Descartes' rule of signs gives exactly one positive root counted with multiplicity, so this root, denoted by $\lambda_\mu$, is simple. Moreover,
\begin{equation*}
\Pi_\mu(1)=-\chihat<0,\qquad \Pi_\mu\!\left(\frac{1}{\sqrt{1-\chihat}}\right)=\frac{\chihat^2\mu}{(1-\chihat)^{\frac{3}{2}}}>0,
\end{equation*}
which yields
\begin{equation}\label{eq:unstable-eigenvalue}
1<\lambda_\mu<\frac{1}{\sqrt{1-\chihat}}.
\end{equation}
The sum of the remaining two roots is negative and their product is positive, since the sum of all three roots is $-\frac{1-\chihat}{\chihat\mu}<0$ and their product is $\frac{1}{\chihat\mu}>0$; thus they are either both negative or conjugate with negative real part. The equilibrium is therefore hyperbolic with a one-dimensional unstable subspace.

An eigenvector corresponding to $\lambda_\mu$ is
\begin{equation*}
v_\mu:=(\lambda_\mu^2-1,-1,-\lambda_\mu).
\end{equation*}
Its components have signs $+,-,-$, and the directional derivative of $G$ along this eigenvector is $1-(1-\chihat)\lambda_\mu^2>0$ by \eqref{eq:unstable-eigenvalue}. The unstable manifold theorem therefore gives the asserted branch; see Teschl~\cite[Theorems~9.4--9.5]{ref21}.
\end{proof}

The inequalities defining $\Omega_\mu$ persist along this branch until the transport coefficient vanishes.

\begin{lemma}\label{lem:invariant-region}
Along the branch selected in Lemma~\ref{lem:unstable-branch}, the inequalities in \eqref{eq:invariant-region} hold as long as $R>0$, and consequently
\begin{equation*}
U_\zeta>0,\qquad P_\zeta<0,\qquad R_\zeta<0.
\end{equation*}
\end{lemma}
\begin{proof}
In $\Omega_\mu$, \eqref{eq:profile-ode} gives $U_\zeta=\frac{UG}{\chihat R}>0$, $P_\zeta=R-\mu<0$, and $R_\zeta=P-U<0$, excluding a first exit through $U=1$, $P=1$, or $R=\mu$. At a first contact with $G=0$, one would have $U_\zeta=0$ and
\begin{equation*}
G_\zeta=-\chihat P_\zeta-(1-\chihat)U_\zeta=-\chihat(R-\mu)>0,
\end{equation*}
contrary to the nonpositive derivative required at a first contact from $G>0$. Thus no first exit through any of these boundaries is possible while $R>0$; the following lemma rules out unbounded growth before $R$ reaches zero.
\end{proof}

The next lemma shows that this boundary is reached at a finite point and gives a relation between the limiting density and signal concentration.

\begin{lemma}\label{lem:finite-endpoint}
For every $\mu\in(0,1)$, the selected branch has a finite endpoint $\zeta_\mu$ such that $R>0$ on $(-\infty,\zeta_\mu)$ and
\begin{equation*}
\lim_{\zeta\to\zeta_\mu^-}R(\zeta)=0.
\end{equation*}
Its finite limits
\begin{equation*}
U_\mu^*:=\lim_{\zeta\to\zeta_\mu^-}U(\zeta),\qquad P_\mu^*:=\lim_{\zeta\to\zeta_\mu^-}P(\zeta)
\end{equation*}
satisfy
\begin{equation}\label{eq:endpoint-relation}
G(U_\mu^*,P_\mu^*)=0,\qquad U_\mu^*=\frac{1-\chihat P_\mu^*}{1-\chihat}>1.
\end{equation}
\end{lemma}
\begin{proof}
\noindent\textbf{Step 1.} \textit{Continuation as long as $R>0$.} Lemma~\ref{lem:invariant-region} gives $0<R<\mu$ and $-\mu<P_\zeta<0$, so $P$ remains finite on bounded intervals. Since $G>0$,
\begin{equation}\label{eq:branch-bound}
1<U<\frac{1-\chihat P}{1-\chihat},
\end{equation}
and $U$ also remains bounded on such intervals. If $R$ stayed bounded away from zero at a finite endpoint, the orbit would remain in a compact subset of the smooth region $R>0$ and could be continued, a contradiction.

\noindent\textbf{Step 2.} \textit{Finite endpoint.} Let $\zeta_\mu$ be the maximal right endpoint of the branch in the region $R>0$. Suppose, for contradiction, that $\zeta_\mu=+\infty$. Since $R$ is strictly decreasing, $R(\zeta)\to R_\infty$ with $0\leq R_\infty<\mu$. Hence $P_\zeta=R-\mu\leq-\delta$ eventually for some $\delta>0$, so $P\to-\infty$. Because $U>1$, the derivative $R_\zeta=P-U$ is then bounded above by a negative constant, contradicting $R>0$. Thus $\zeta_\mu<\infty$, and Step~1 implies that $R(\zeta)\to0$ as $\zeta\to\zeta_\mu^-$.

\noindent\textbf{Step 3.} \textit{Relation between the endpoint values.} The bound $|P_\zeta|\leq\mu$ gives a finite limit $P_\mu^*$, and monotonicity and \eqref{eq:branch-bound} give a finite limit $U_\mu^*$ with $P_\mu^*<1<U_\mu^*$. The endpoint value of $G$ is nonnegative. If it were positive, continuity would give $G(U(\zeta),P(\zeta))\geq\gamma>0$ near $\zeta_\mu$, and the boundedness of $U-P$ would give
\begin{equation*}
R(\zeta)=\int_\zeta^{\zeta_\mu}(U(s)-P(s))\,\dd s\leq C(\zeta_\mu-\zeta).
\end{equation*}
Consequently,
\begin{equation*}
U_\zeta=\frac{UG}{\chihat R}\geq\frac{\gamma}{\chihat C(\zeta_\mu-\zeta)},
\end{equation*}
which gives a logarithmic divergence of $U$ at the endpoint, contrary to $U_\mu^*<\infty$. Thus $G(U_\mu^*,P_\mu^*)=0$, proving \eqref{eq:endpoint-relation}.
\end{proof}

\subsection{Signal bounds and matching}

Having established the finite endpoint in Lemma~\ref{lem:finite-endpoint}, we next derive bounds for the endpoint value of the signal profile, which will be used in the matching argument.

\begin{lemma}\label{lem:endpoint-pressure}
For every $\mu\in(0,1)$, the signal concentration at the endpoint satisfies
\begin{equation}\label{eq:endpoint-pressure-bounds}
1-\mu<P_\mu^*<1-\sqrt{1-\chihat}\,\mu.
\end{equation}
\end{lemma}
\begin{proof}
Along the branch, $0<R<\mu$ and \eqref{eq:branch-bound} gives
\begin{equation*}
1-P<U-P<\frac{1-P}{1-\chihat}.
\end{equation*}
Using $P_\zeta=R-\mu$ and $R_\zeta=P-U$, one obtains
\begin{equation*}
\frac{\dd}{\dd\zeta}\bigl[(\mu-R)^2-(1-P)^2\bigr]=2(\mu-R)(U-1)>0
\end{equation*}
and
\begin{equation*}
\frac{\dd}{\dd\zeta}\left[(\mu-R)^2-\frac{(1-P)^2}{1-\chihat}\right]=2(\mu-R)\left[U-P-\frac{1-P}{1-\chihat}\right]<0.
\end{equation*}
Both expressions in square brackets tend to zero as $\zeta\to-\infty$; their strict monotonicity therefore gives a positive endpoint value for the first and a negative endpoint value for the second. Setting $R=0$ and $P=P_\mu^*$ proves \eqref{eq:endpoint-pressure-bounds}.
\end{proof}

Define the matching function by $\mathcal M(\mu):=P_\mu^*-\mu$. The strict bounds in Lemma~\ref{lem:endpoint-pressure} give
\begin{equation}\label{eq:matching-signs}
\mathcal M\!\left(\frac{1}{2}\right)>0,\qquad \mathcal M\!\left(\frac{1}{1+\sqrt{1-\chihat}}\right)<0.
\end{equation}
To use the opposite signs in \eqref{eq:matching-signs} to find a matching parameter, we first prove continuous dependence of the endpoint value $P_\mu^*$ on the shooting parameter.

\begin{lemma}\label{lem:matching-continuity}
The endpoint value $P_\mu^*$ and the matching function $\mathcal M(\mu)$ depend continuously on $\mu\in(0,1)$.
\end{lemma}
\begin{proof}
Fix $\mu_0\in(0,1)$.

\noindent\textbf{Step 1.} \textit{Choice of initial points.} On $R>0$, the vector field in \eqref{eq:profile-ode} is smooth in the state and parameter, and Lemma~\ref{lem:unstable-branch} gives a hyperbolic equilibrium with a simple positive eigenvalue. The unstable manifold therefore depends smoothly on $\mu$; see Teschl~\cite[Theorem~9.6]{ref21}. Choose a sufficiently small $\delta>0$ so that the selected branches for $\mu$ near $\mu_0$ intersect $U=1+\delta$ at points where $U_\zeta>0$, and shift each orbit so that $U_\mu(0)=1+\delta$. The corresponding initial points depend continuously on $\mu$. For a sufficiently small $\varepsilon>0$, let $\tau_\varepsilon(\mu)$ be the first value of $\zeta$ at which the shifted orbit satisfies $R=\varepsilon$. Since $R_\zeta=P-U<0$, continuous dependence and the implicit function theorem give continuity of $\tau_\varepsilon(\mu)$ and of the corresponding values
\begin{equation*}
U_\mu^\varepsilon:=U_\mu(\tau_\varepsilon(\mu)),\qquad P_\mu^\varepsilon:=P_\mu(\tau_\varepsilon(\mu))
\end{equation*}
near each parameter where $R=\varepsilon$ is reached; see Teschl~\cite[Theorem~2.11]{ref21}.

\noindent\textbf{Step 2.} \textit{Uniform control near the endpoint.} Along the selected branch,
\begin{equation*}
\frac{\dd}{\dd\zeta}(U-P)=\frac{UG}{\chihat R}+\mu-R>0.
\end{equation*}
Because $U_{\mu_0}^*-P_{\mu_0}^*>0$, choose $\varepsilon_0>0$ small enough that the $\mu_0$ orbit reaches $R=\varepsilon_0$ after crossing $U=1+\delta$ and has $U_{\mu_0}^{\varepsilon_0}-P_{\mu_0}^{\varepsilon_0}>0$. By continuous dependence at $R=\varepsilon_0$, there are a compact interval $I\subset(0,1)$ containing $\mu_0$ in its interior and a constant $d>0$ such that all the shifted orbits reach $R=\varepsilon_0$ and
\begin{equation*}
U_\mu^{\varepsilon_0}-P_\mu^{\varepsilon_0}\geq d,\qquad \mu\in I.
\end{equation*}
Monotonicity of $U-P$ gives the same bound on the part of each orbit where $0<R\leq\varepsilon_0$.
Thus, for $0<\varepsilon\leq\varepsilon_0$, the estimates $0<\zeta_\mu-\tau_\varepsilon(\mu)\leq\frac{\varepsilon}{d}$ and $|P_\zeta|=\mu-R\leq\sup I$ give
\begin{equation}\label{eq:endpoint-continuity-estimate}
|P_\mu^*-P_\mu^\varepsilon|\leq\frac{\sup I}{d}\varepsilon,\qquad \mu\in I,\quad0<\varepsilon\leq\varepsilon_0.
\end{equation}

For each fixed sufficiently small $\varepsilon$, the map $\mu\mapsto P_\mu^\varepsilon$ is continuous on $I$, and \eqref{eq:endpoint-continuity-estimate} gives uniform convergence to $P_\mu^*$ as $\varepsilon$ decreases to zero. Thus $\mu\mapsto P_\mu^*$ is continuous at $\mu_0$; since $\mu_0$ was arbitrary, both $P_\mu^*$ and $\mathcal M$ are continuous on $(0,1)$.
\end{proof}

Next, we use Lemma~\ref{lem:matching-continuity} and the opposite signs in \eqref{eq:matching-signs} to construct the sharp profile. The intermediate value theorem gives a parameter $\mu_*$ in the interval \eqref{eq:matching-parameter} such that
\begin{equation*}
P_{\mu_*}^*=\mu_*.
\end{equation*}
Translate this orbit so that its endpoint is zero, and extend the dimensionless profiles to the empty region by
\begin{equation*}
U(\zeta)=0,\qquad P(\zeta)=\mu_*e^{-\zeta},\qquad \zeta\geq0.
\end{equation*}
The signal profile and its first derivative match across the interface because
\begin{equation*}
P(0^-)=P(0^+)=\mu_*,\qquad P_\zeta(0^-)=R(0)-\mu_*=-\mu_*=P_\zeta(0^+).
\end{equation*}
Writing $\widetilde U,\widetilde P$ for these dimensionless profiles and returning to the original coordinate by $U(z)=\widetilde U(\frac{z}{\sigma})$, $P(z)=\widetilde P(\frac{z}{\sigma})$, we obtain a bounded $C^1$ profile $P$ satisfying the signal equation in the sense of distributions. The difference of any two bounded solutions of that equation is of the form $Ae^{\frac{z}{\sigma}}+Be^{-\frac{z}{\sigma}}$; boundedness on $\R$ forces $A=B=0$, so $P=\rho*U$.

The scaling \eqref{eq:wave-rescaling} and the relation \eqref{eq:endpoint-relation} give the formulas for the speed and interface density \eqref{eq:wave-interface}. Their bounds follow from \eqref{eq:matching-parameter}, using
\begin{equation*}
\frac{\chihat}{1+\sqrt{1-\chihat}}=1-\sqrt{1-\chihat}
\end{equation*}
and the fact that the interface density decreases with $\mu_*$. This proves \eqref{eq:wave-speed-bounds}--\eqref{eq:interface-density-bounds}.

The scaling gives $Q>0$ on $(-\infty,0)$ and $Q(0)=0$, and \eqref{eq:empty-pressure} yields
\begin{equation*}
Q(z)=\chihat\sigma\mu_*\bigl(1-e^{-\frac{z}{\sigma}}\bigr),\qquad z\geq0.
\end{equation*}
The product $QU$ is continuously differentiable on each side, has zero limits from both sides at the interface, and satisfies $(QU)'=U(1-U)$ away from it. Since $U$ is bounded, this derivative is locally integrable, and the matching limits exclude a Dirac mass at the interface. Consequently, \eqref{eq:sharp-conservative} holds on $\R$. Monotonicity and boundedness on the occupied side, together with the finite jump, give $U\in BV_{\mathrm{loc}}(\R)$.

\subsection{Verification of the integrated solution}

The preceding construction gives the parameter range, profile properties, and explicit bounds in Theorem~\ref{thm:sharp-wave}; it remains to verify that the resulting wave satisfies Definition~\ref{def:integrated-solution}.

\begin{proof}[Proof of Theorem~\ref{thm:sharp-wave}]
Since $P=\rho*U$ with $U$ bounded, one has $P\in W^{2,\infty}(\R)$, and the velocity $\chi P'(x-ct)$ is bounded and globally Lipschitz in $x$. Thus \eqref{eq:characteristics} has a classical flow whose spatial maps are increasing bijections of $\R$, and both these maps and their inverses are Lipschitz continuous. Define the characteristic coordinate in the moving frame by
\begin{equation*}
Z(t,x):=h(t,x)-ct,
\end{equation*}
so that
\begin{equation}\label{eq:moving-characteristic}
\frac{\dd}{\dd t}Z(t,x)=Q(Z(t,x)).
\end{equation}
The only zero of $Q$ is $0$, and its Lipschitz continuity prevents a solution of \eqref{eq:moving-characteristic} starting away from zero from reaching the interface in finite time. On the occupied side, the classical profile equation gives
\begin{equation*}
\frac{\dd}{\dd t}U(Z(t,x))=U(Z(t,x))\bigl[1-\chihat P(Z(t,x))-(1-\chihat)U(Z(t,x))\bigr].
\end{equation*}
For initial labels on the empty side, both sides vanish; at the interface, the representative $U(0)=0$ and $Q(0)=0$ give the same identity. The bounded right-hand side ensures that $t\mapsto U(Z(t,x))$ is absolutely continuous on every bounded time interval.

Finally, translation invariance gives $P(\cdot-ct)=\rho*U(\cdot-ct)$, and Lemma~\ref{lem:weighted-composition}, applied to translations, gives time continuity in $L^1_\eta(\R)$. All conditions in Definition~\ref{def:integrated-solution} hold, so the constructed solution is a traveling wave in the sense of Definition~\ref{def:traveling-wave}.
\end{proof}

\appendix
\section{Numerical Methods}\label{sec:appendix}

We describe the numerical methods used for the Cauchy problem and the traveling wave profiles in Sec.~\ref{sec:numerics}.

\subsection{Approximation of the Cauchy problem}

We use an explicit Euler method in time and an upwind scheme for the transport term. On a uniform mesh of $[a,b]$, let $u_i^n$ denote the average density in cell $i$ at time $t^n$, with $\Delta x=\frac{b-a}{N}$ and $\Delta t^n=t^{n+1}-t^n$. The scheme reads
\begin{equation}\label{eq:numerical-update}
\frac{u_i^{n+1}-u_i^n}{\Delta t^n}+\frac{G_{i+\frac{1}{2}}^n-G_{i-\frac{1}{2}}^n}{\Delta x}=u_i^n(1-u_i^n),\qquad i=1,\ldots,N,
\end{equation}
where the numerical flux is defined by
\begin{equation*}
G_{i+\frac{1}{2}}^n=
\begin{cases}
v_{i+\frac{1}{2}}^n u_i^n,&v_{i+\frac{1}{2}}^n\geq0,\\[2pt]
v_{i+\frac{1}{2}}^n u_{i+1}^n,&v_{i+\frac{1}{2}}^n<0,
\end{cases}
\qquad i=1,\ldots,N-1.
\end{equation*}
The velocity is given by
\begin{equation*}
v_{i+\frac{1}{2}}^n=\chi\frac{p_{i+1}^n-p_i^n}{\Delta x},\qquad i=0,\ldots,N,
\end{equation*}
where the signal is obtained by solving
\begin{equation*}
p_i^n-\sigma^2\frac{p_{i+1}^n-2p_i^n+p_{i-1}^n}{\Delta x^2}=u_i^n,\qquad i=1,\ldots,N,
\end{equation*}
subject to the homogeneous Neumann conditions
\begin{equation*}
p_0^n=p_1^n,\qquad p_{N+1}^n=p_N^n.
\end{equation*}
These conditions give zero velocity at the exterior faces, so the boundary fluxes are
\begin{equation*}
G_{\frac{1}{2}}^n=G_{N+\frac{1}{2}}^n=0.
\end{equation*}
Consequently, summing \eqref{eq:numerical-update} over the cells yields
\begin{equation*}
\Delta x\sum_{i=1}^N(u_i^{n+1}-u_i^n)=\Delta t^n\Delta x\sum_{i=1}^N u_i^n(1-u_i^n),
\end{equation*}
which gives conservation of discrete mass when the reaction term is omitted.

To preserve nonnegativity, write $V^n=\max_{0\leq i\leq N}|v_{i+\frac{1}{2}}^n|$ and choose
\begin{equation*}
\Delta t^n=\min\left\{\frac{0.35\Delta x}{V^n},\frac{0.20}{\max\{1,\|u^n\|_{\ell^\infty}\}},T_{\mathrm{next}}-t^n\right\},
\end{equation*}
where $\|u^n\|_{\ell^\infty}=\max_{1\leq i\leq N}|u_i^n|$, the first quantity is $+\infty$ if $V^n=0$, and $T_{\mathrm{next}}$ is the next chosen output time. For $u^n\geq0$, this choice gives
\begin{equation*}
\Delta t^n\left(\frac{2V^n}{\Delta x}+\max\{1,\|u^n\|_{\ell^\infty}\}\right)\leq0.90,
\end{equation*}
so all coefficients in the density update are nonnegative.

The reference computation uses $[a,b]=[-100,100]$, $N=4000$, $\sigma=1$, and \mbox{$\chihat=\frac{1}{2}$}, with the initial values given by the exact cell averages of \eqref{eq:initial-front} and output times $t=1,5,10,50,100$. For $t>0$, the rightmost level positions are obtained by linear interpolation between the rightmost pair of neighboring cell centers for which the selected level lies between the two density values; at $t=0$, the exact positions $1-2\ell$ are used. The maximum over the accepted time steps defines the turning point, and the refinement computations use $N=4000,8000,16000$.

\subsection{Computation of the shooting profiles}

We compute the traveling wave profiles by integrating \eqref{eq:profile-ode} from a point near the occupied equilibrium. For $0<\chihat<1$ and $\mu\in(0,1)$, the initial point is
\begin{equation*}
(U,P,R)=(1,1,\mu)+10^{-8}\frac{v_\mu}{\|v_\mu\|_\infty},
\end{equation*}
where $v_\mu$ is the eigenvector specified in the proof of Lemma~\ref{lem:unstable-branch}. The integration uses the DOP853 Runge--Kutta method with relative tolerance $10^{-10}$, absolute tolerance $10^{-12}$, and maximum step size $0.2$, and stops when $R$ first reaches $10^{-7}$. For $\chihat=0.25,0.50,0.75$, the numerical matching parameter $\mu_*$ is obtained by applying Brent's method to the matching function in \eqref{eq:numerical-matching} on $[0.45,0.75]$, with relative and absolute root tolerances $10^{-12}$. The matching functions in Fig.~\ref{fig:matching} are evaluated at $141$ equally spaced values of $\mu$ in $[0.2,0.9]$, and the tests in Table~\ref{tab:stopping-levels} use stopping levels $10^{-6},10^{-7},10^{-8}$; the corresponding initialization tests use displacements $10^{-7},10^{-8},10^{-9}$.

To draw the sharp profiles, we shift the stopping point to $\zeta=0$ and replace the terminal values of $P$ and $R$ by $\mu_*$ and $0$, respectively. The left limit $U(0^-)$ is set equal to the interface density in \eqref{eq:wave-interface}, and the profiles in the empty region are then defined by
\begin{equation*}
U(\zeta)=0,\qquad P(\zeta)=\mu_*e^{-\zeta},\qquad R(\zeta)=\mu_*(1-e^{-\zeta}),\qquad \zeta\geq0.
\end{equation*}
The occupied and empty density branches are drawn separately, with an open circle at $U(0^-)$ and a filled circle at $U(0)=0$. This endpoint reconstruction is used for plotting and does not alter the stopping section or the matching function in \eqref{eq:numerical-matching}.

\section*{Acknowledgments}
Xinyue Cao was supported by the China Scholarship Council under Grant No.\ 202506040020.

\end{document}